\documentclass[10pt,a4paper]{article}
\usepackage{amsmath,amssymb,amsthm}

\numberwithin{equation}{section}
\newtheorem{theorem}{Theorem}[section]
\newtheorem{lemma}{Lemma}[section]
\newtheorem{corollary}{Corollary}[section]
\theoremstyle{definition}
\newtheorem{definition}{Definition}[section]
\newtheorem{remark}{Remark}[section]
\newtheorem{example}{Examples}[section]

\newcommand{\eHs}{{}_{e^{(r)}H^{(q)}}s}          
\newcommand{\eHas}{{}_{e^{(r)}H^{(q)}}\mathfrak{s}}  
\newcommand{\eH}{{}_{e^{(r)}}H}                   
\newcommand{\Dx}{D_x}
\newcommand{\Y}{(yD_yy)}
\newcommand{\X}{\big(x+qz\Dx^{\,q-1}+r\,\Y\Dx^{\,r-1}\big)}
\newcommand{\M}{\hat M}
\newcommand{\Pp}{\hat P}

\title{Analytical approach to Sheffer based hybrid polynomials with their applications}
\author{Mohammad Shadab\\[4pt]
Department of Applied Sciences and Humanities,\\ School of Engineering and Technology,\\ IIMT University, Kowledge Park-III\\ Greater  Noida-201013 (UP), India\\
\small \texttt{shadabmohd786@gmail.com}}
\date{}

\begin{document}
\maketitle

\begin{abstract}
We introduce a new family of special polynomials, the 2-variable truncated exponential based
Gould--Hopper--Sheffer polynomials (2VTEGHSP), by combining three classical ingredients: the
2-variable truncated exponential polynomials, the Gould--Hopper polynomials and the Sheffer
sequences. The construction rests on the monomiality principle. We obtain the generating function,
the multiplicative and derivative operators and the differential equation of the new family,
together with operational rules linking it to the Sheffer, Gould--Hopper--Sheffer and 2-variable
truncated-exponential based Sheffer polynomials. These rules carry identities for classical
polynomials over to the new setting; we use them for the Hermite, Laguerre, Poisson--Charlier,
Bernoulli and Euler members, and we also derive summation formulae and a recurrence relation. Two
applications are given. The exponential member turns out to count a class of set partitions with
three kinds of blocks, and for the Hermite and Laguerre members we count the real zeros exactly and
look at how the zeros spread in the complex plane. We close with an integral representation.
\end{abstract}



\section{Introduction and preliminaries}

Many of the polynomials met in mathematical physics, such as those of Hermite, Laguerre and
Charlier, arise as solutions of differential or difference equations, and much of their usefulness
comes from their generating functions, recurrences and operational representations. One convenient
way to organize this material is the \emph{monomiality principle}. The idea goes back to
Steffensen \cite{Steffensen}, who spoke of \emph{poweroids}; Dattoli \cite{Dattoli2000} and Dattoli
et al.\ \cite{DLRC} later recast it in the form used today. Roughly speaking, a polynomial family is
quasi-monomial if some pair of operators acts on it the way multiplication by $x$ and
differentiation act on $x^n$. Once those two operators are known, a good deal of the theory of the
family follows almost automatically.

The principle is especially handy for building \emph{hybrid} families. If the variable of one
family is replaced by the multiplicative operator of another, the result is a new family that keeps
features of both. The Hermite-based Appell polynomials \cite{KYKH}, the Hermite-based Sheffer
polynomials \cite{KAY}, the Gould--Hopper--Sheffer polynomials \cite{KR} and the 2-variable
truncated-exponential based Sheffer polynomials \cite{KYA} were all obtained in this way. A
different line of work, started by Costabile and Longo \cite{CL}, describes the Appell polynomials
through determinants, and it too has been carried over to several hybrid families.

We recall the following definition:

\begin{definition}\label{D1.1}
The polynomial set $\{p_n(x)\}_{n\in\mathbb N}$ is \emph{quasi-monomial} if there exist two
operators $\M$ and $\Pp$, called respectively the multiplicative and derivative operator,
satisfying for all $n\in\mathbb N$ the identities
\begin{equation}\label{1.1}
\M\{p_n(x)\}=p_{n+1}(x)
\end{equation}
and
\begin{equation}\label{1.2}
\Pp\{p_n(x)\}=n\,p_{n-1}(x).
\end{equation}
\end{definition}

The operators $\M$ and $\Pp$ must satisfy the commutation relation
\begin{equation}\label{1.comm}
[\Pp,\M]=\Pp\M-\M\Pp=\hat 1
\end{equation}
and thus display a Weyl group structure. If the considered polynomial set $\{p_n(x)\}$ is
quasi-monomial, its properties can easily be derived from those of the operators $\M$ and $\Pp$.
In fact, the following hold:

\begin{enumerate}
\item[(i)] Combining the recurrences (\ref{1.1}) and (\ref{1.2}), we have
\begin{equation}\label{1.3}
\M\Pp\{p_n(x)\}=n\,p_n(x),
\end{equation}
which can be interpreted as the differential equation satisfied by $p_n(x)$, if $\M$ and $\Pp$
possess a differential realization.
\item[(ii)] Assuming that $p_0(x)=1$, the polynomials $p_n(x)$ can be explicitly constructed as
\begin{equation}\label{1.4}
p_n(x)=\M^{\,n}\{p_0(x)\}=\M^{\,n}\{1\}.
\end{equation}
\item[(iii)] Identity (\ref{1.4}) implies that the exponential generating function of $p_n(x)$ can be
given in the form
\begin{equation}\label{1.4b}
\exp(t\M)\{1\}=\sum_{n=0}^{\infty}p_n(x)\frac{t^n}{n!},\qquad |t|<\infty .
\end{equation}
\end{enumerate}

These facts can be put to use in several ways: to study known polynomials, to write solutions of
certain partial differential equations in operational form and, most relevant here, to produce new
families by mixing operators \cite{DSC}. Quasi-monomiality has also been used in connection with
isospectral problems \cite{Miller,ST}, through the correspondence
\begin{equation}\label{1.iso}
\M\Longleftrightarrow x,\qquad \Pp\Longleftrightarrow D_x,\qquad p_n(x)\Longleftrightarrow x^n .
\end{equation}

\medskip
\noindent\textbf{Sheffer sequences.}
Among polynomial sequences, the Sheffer sequences, introduced by Sheffer \cite{Sheffer}, form one
of the most useful classes. They can be defined in several equivalent ways; the two most common use
a generating function and a differential recurrence. A polynomial sequence
$\{s_n(x)\}_{n=0}^{\infty}$, $s_n(x)$ being of degree $n$, is called Sheffer A-type zero
\cite[p.~222]{Rainville} (hereafter, Sheffer-type) if it possesses the exponential generating function
\begin{equation}\label{1.5}
A(t)\exp\big(xH(t)\big)=\sum_{n=0}^{\infty}s_n(x)\frac{t^n}{n!},
\end{equation}
where $A(t)$ and $H(t)$ have (at least formal) expansions
\begin{equation}\label{1.5ab}
A(t)=\sum_{n=0}^{\infty}A_n\frac{t^n}{n!},\quad A_0\neq0;\qquad
H(t)=\sum_{n=1}^{\infty}H_n\frac{t^n}{n!},\quad H_1\neq0 .
\end{equation}

Properties of Sheffer sequences are naturally handled within the framework of modern classical
umbral calculus by Roman \cite{Roman}. Let $f(t)$ be a delta series and $g(t)$ an invertible series,
\begin{equation}\label{1.delta}
f(t)=\sum_{n=0}^{\infty}f_n\frac{t^n}{n!},\quad f_0=0,\ f_1\neq0;\qquad
g(t)=\sum_{n=0}^{\infty}g_n\frac{t^n}{n!},\quad g_0\neq0 .
\end{equation}
Then there exists a unique sequence $s_n(x)$ of polynomials satisfying the orthogonality conditions
\cite[p.~17]{Roman}
\begin{equation}\label{1.orth}
\big\langle g(t)f(t)^k\,\big|\,s_n(x)\big\rangle=n!\,\delta_{n,k},\qquad n,k\ge0 .
\end{equation}
The sequence $s_n(x)$ is called the Sheffer sequence for the pair $(g(t),f(t))$; it is uniquely
determined by the two power series (\ref{1.delta}) \cite[Theorem 2.3.4]{Roman}, and its exponential
generating function is
\begin{equation}\label{1.6}
\frac{1}{g(f^{-1}(t))}\exp\big(xf^{-1}(t)\big)=\sum_{n=0}^{\infty}s_n(x)\frac{t^n}{n!},
\end{equation}
for all $x\in\mathbb C$, where $f^{-1}(t)$ is the compositional inverse of $f(t)$. In view of
(\ref{1.5}) and (\ref{1.6}), we have
\begin{equation}\label{1.7}
A(t)=\frac{1}{g(f^{-1}(t))},\qquad H(t)=f^{-1}(t).
\end{equation}

The Sheffer sequence for $(1,f(t))$ is called the \emph{associated Sheffer sequence}
$\mathfrak s_n(x)$ for $f(t)$; its generating function is $\exp\big(xH(t)\big)$ and it is of
binomial type. The Sheffer sequence for $(g(t),t)$ is the \emph{Appell sequence} $A_n(x)$ for
$g(t)$, with generating function $A(t)e^{xt}$; the Bernoulli polynomials ($A(t)=t/(e^t-1)$) and the
Euler polynomials ($A(t)=2/(e^t+1)$) are the best known examples. Every Sheffer sequence satisfies
the Sheffer identity \cite{Roman}
\begin{equation}\label{1.sid}
s_n(x+w)=\sum_{k=0}^{n}\binom nk s_k(x)\,\mathfrak s_{n-k}(w),
\end{equation}
where $\mathfrak s_n(x)$ is the associated sequence for the same $f(t)$. Moreover, the Sheffer
polynomials are quasi-monomial under the action of the operators
\begin{equation}\label{1.8}
\M_s=\Big(x-\frac{g'(\Dx)}{g(\Dx)}\Big)\frac{1}{f'(\Dx)},\qquad \Pp_s=f(\Dx),
\end{equation}
which for the Appell sequences reduce to $\M_A=x+A'(\Dx)/A(\Dx)$ and $\Pp_A=\Dx$.

The Sheffer class is large. It includes the Hermite, Laguerre, Poisson--Charlier, actuarial,
Mittag-Leffler, exponential and Bessel polynomials and the Bernoulli polynomials of the second
kind, which between them turn up in physics, number theory, combinatorics and probability.
Tables~\ref{tabS} and~\ref{tabA} list the members we use later.

\begin{table}[ht]
\centering\small
\caption{Some known Sheffer polynomials.}\label{tabS}
\renewcommand{\arraystretch}{1.8}
\begin{tabular}{@{}c l l l l@{}}
\hline
S.\ No. & $A(t)$ & $H(t)$ & Generating function & Polynomials\\
\hline
I. & $e^{-t^m}$ & $\nu t$ & $\exp(\nu xt-t^m)=\sum H_{n,m,\nu}(x)\frac{t^n}{n!}$ & Gen.\ Hermite $H_{n,m,\nu}(x)$ \cite{Lahiri}\\
II. & $(1-t)^{-\alpha-1}$ & $\frac{t}{t-1}$ & $\frac{1}{(1-t)^{\alpha+1}}\exp\big(\frac{xt}{t-1}\big)=\sum L_n^{(\alpha)}(x)t^n$ & Gen.\ Laguerre $n!L_n^{(\alpha)}(x)$ \cite{Andrews,Rainville}\\
III. & $e^{\beta t}$ & $1-e^t$ & $\exp\big(\beta t+x(1-e^t)\big)=\sum a_n^{(\beta)}(x)\frac{t^n}{n!}$ & Actuarial $a_n^{(\beta)}(x)$ \cite{BoasBuck}\\
IV. & $e^{-t}$ & $\ln(1+\frac ta)$ & $e^{-t}(1+\frac ta)^x=\sum c_n(x;a)\frac{t^n}{n!}$ & Poisson--Charlier $c_n(x;a)$ \cite{Szego,Jordan}\\
V. & $(1+(1+t)^\lambda)^{-\mu}$ & $\ln(1+t)$ & $\frac{(1+t)^x}{(1+(1+t)^\lambda)^{\mu}}=\sum s_n(x;\lambda,\mu)\frac{t^n}{n!}$ & Peters $s_n(x;\lambda,\mu)$ \cite{BoasBuck}\\
VI. & $\frac{t}{\ln(1+t)}$ & $\ln(1+t)$ & $\frac{t}{\ln(1+t)}(1+t)^x=\sum b_n(x)\frac{t^n}{n!}$ & Bernoulli 2nd kind $b_n(x)$ \cite{Jordan}\\
VII. & $\frac{2}{2+t}$ & $\ln(1+t)$ & $\frac{2}{2+t}(1+t)^x=\sum r_n(x)\frac{t^n}{n!}$ & Related polynomials $r_n(x)$ \cite{Jordan}\\
\hline
\end{tabular}
\end{table}

\begin{table}[ht]
\centering\small
\caption{Some known associated Sheffer polynomials.}\label{tabA}
\renewcommand{\arraystretch}{1.8}
\begin{tabular}{@{}c l l l@{}}
\hline
S.\ No. & $H(t)$ & Generating function & Polynomials\\
\hline
I. & $\ln\frac{1+t}{1-t}$ & $\big(\frac{1+t}{1-t}\big)^x=\sum M_n(x)\frac{t^n}{n!}$ & Mittag-Leffler $M_n(x)$ \cite{Bateman}\\
II. & $e^t-1$ & $\exp\big(x(e^t-1)\big)=\sum \varphi_n(x)\frac{t^n}{n!}$ & Exponential $\varphi_n(x)$ \cite{Bell}\\
III. & $\ln(1+t)$ & $(1+t)^x=\sum (x)_n\frac{t^n}{n!}$ & Lower factorial $(x)_n$ \cite{Roman}\\
IV. & $1-\sqrt{1-2t}$ & $\exp\big(x(1-\sqrt{1-2t})\big)=\sum p_n(x)\frac{t^n}{n!}$ & Bessel $p_n(x)$ \cite{KrallFrink,Carlitz}\\
\hline
\end{tabular}
\end{table}

Using (\ref{1.8}) in its equivalent form
$\M_s=x\,H'\big(H^{-1}(\Dx)\big)+A'\big(H^{-1}(\Dx)\big)/A\big(H^{-1}(\Dx)\big)$, $\Pp_s=H^{-1}(\Dx)$,
the multiplicative and derivative operators of the Sheffer polynomials of Table~\ref{tabS} are
obtained; they are listed in Table~\ref{tabOp}. We shall use them repeatedly: replacing $x$ in any of them by the multiplicative operator of
another family gives the operators of the corresponding hybrid family.

\begin{table}[ht]
\centering\small
\caption{Multiplicative and derivative operators of the Sheffer polynomials of Table~\ref{tabS}.}\label{tabOp}
\renewcommand{\arraystretch}{2}
\begin{tabular}{@{}c l l l@{}}
\hline
S.\ No. & Polynomials & $\M_s$ & $\Pp_s$\\
\hline
I. & $H_{n,m,\nu}(x)$ & $\nu x-\dfrac{m}{\nu^{m-1}}\Dx^{\,m-1}$ & $\dfrac{\Dx}{\nu}$\\
II. & $n!L_n^{(\alpha)}(x)$ & $-x(\Dx-1)^2+(\alpha+1)(1-\Dx)$ & $\dfrac{\Dx}{\Dx-1}$\\
III. & $a_n^{(\beta)}(x)$ & $x(\Dx-1)+\beta$ & $\ln(1-\Dx)$\\
IV. & $c_n(x;a)$ & $\dfrac{x}{a}e^{-\Dx}-1$ & $a(e^{\Dx}-1)$\\
V. & $s_n(x;\lambda,\mu)$ & $xe^{-\Dx}-\dfrac{\mu\lambda e^{(\lambda-1)\Dx}}{1+e^{\lambda\Dx}}$ & $e^{\Dx}-1$\\
VI. & $b_n(x)$ & $xe^{-\Dx}+\dfrac{\Dx-1+e^{-\Dx}}{\Dx(e^{\Dx}-1)}$ & $e^{\Dx}-1$\\
VII. & $r_n(x)$ & $xe^{-\Dx}-\dfrac{1}{e^{\Dx}+1}$ & $e^{\Dx}-1$\\
\hline
\end{tabular}
\end{table}

For the associated Sheffer polynomials of Table~\ref{tabA} the term $A'/A$ is absent; for example,
the exponential polynomials have $\M=x(1+\Dx)$, $\Pp=\ln(1+\Dx)$, and the lower factorial
polynomials have $\M=xe^{-\Dx}$, $\Pp=e^{\Dx}-1$.

\medskip
\noindent\textbf{Truncated exponential polynomials.}
The truncated exponential polynomials $e_n(x)$ \cite{Andrews}, defined by the series
\begin{equation}\label{1.te}
e_n(x)=\sum_{k=0}^{n}\frac{x^k}{k!},
\end{equation}
are the first $(n+1)$ terms of the Maclaurin series of $e^x$. They occur in problems of optics and quantum mechanics, but received little systematic attention
until the paper of Dattoli et al.\ \cite{Dattoli2003}. Most of their properties follow from (\ref{1.te}); for instance
\begin{equation}\label{1.terec}
e_n(x)-e_{n-1}(x)=\frac{x^n}{n!},\qquad \frac{d}{dx}e_n(x)=e_{n-1}(x).
\end{equation}
We also note the integral representation
\begin{equation}\label{1.teint}
e_n(x)=\frac{1}{n!}\int_0^{\infty}e^{-\xi}(x+\xi)^n\,d\xi,
\end{equation}
which is a consequence of $n!=\int_0^\infty e^{-\xi}\xi^n\,d\xi$. Consequently, $e_n(x)$ are
specified by the generating function \cite[p.~596]{Dattoli2003}
\begin{equation}\label{1.tegf}
\frac{e^{xt}}{1-t}=\sum_{n=0}^{\infty}e_n(x)\,t^n .
\end{equation}
Applications suggest several extensions of $e_n(x)$. The higher-order truncated exponential polynomials are defined by
\cite[p.~598]{Dattoli2003}
\begin{equation}\label{1.ter}
{}_{[r]}e_n(x)=\sum_{k=0}^{[n/r]}\frac{x^{n-rk}}{(n-rk)!},\qquad
\frac{e^{xt}}{1-t^r}=\sum_{n=0}^{\infty}{}_{[r]}e_n(x)\,t^n,
\end{equation}
and a 2-variable extension of order 2 is given by \cite[p.~599]{Dattoli2003}
\begin{equation}\label{1.te2}
{}_{[2]}e_n(x,y)=\sum_{k=0}^{[n/2]}\frac{y^kx^{n-2k}}{(n-2k)!},\qquad
\frac{e^{xt}}{1-yt^2}=\sum_{n=0}^{\infty}{}_{[2]}e_n(x,y)\,t^n .
\end{equation}

Two-variable versions are often more flexible: identities that are awkward in one variable become
easy, and new families can be built from them. Here we need the
2-variable truncated exponential polynomials (2VTEP) $e_n^{(r)}(x,y)$ of order $r$ \cite{DMS},
specified by the generating function
\begin{equation}\label{1.9}
\frac{e^{xt}}{1-yt^r}=\sum_{n=0}^{\infty}e_n^{(r)}(x,y)\frac{t^n}{n!},
\qquad\text{so that}\qquad
e_n^{(r)}(x,y)=n!\sum_{k=0}^{[n/r]}\frac{y^k x^{n-rk}}{(n-rk)!}.
\end{equation}
In view of (\ref{1.tegf})--(\ref{1.9}), we have the special cases
\begin{equation}\label{1.tesp}
\frac{e_n^{(2)}(x,y)}{n!}={}_{[2]}e_n(x,y),\qquad
\frac{e_n^{(r)}(x,1)}{n!}={}_{[r]}e_n(x),\qquad
\frac{e_n^{(1)}(x,1)}{n!}=e_n(x).
\end{equation}
The 2VTEP are quasi-monomial under the action of the operators \cite{DMS}
\begin{equation}\label{1.10}
\M_{e^{(r)}}=x+r\,\Y\Dx^{\,r-1},\qquad \Pp_{e^{(r)}}=\Dx,
\end{equation}
where $\Y$ denotes the operator $y\frac{\partial}{\partial y}y$. The essential property of this
operator, used repeatedly below, is
\begin{equation}\label{1.11}
\Y^{k}\{1\}=k!\,y^k,\qquad\text{hence}\qquad
\exp\big(\lambda\,\Y\big)\{1\}=\frac{1}{1-\lambda y},\qquad |\lambda y|<1 .
\end{equation}

\medskip
\noindent\textbf{Gould--Hopper polynomials.}
The Gould--Hopper polynomials (GHP) $H_n^{(q)}(x,z)$ \cite{GouldHopper}, also called higher-order
Hermite or Kamp\'e de F\'eriet polynomials, are defined by the series and the generating function
\begin{equation}\label{1.12}
H_n^{(q)}(x,z)=n!\sum_{k=0}^{[n/q]}\frac{z^k x^{n-qk}}{k!\,(n-qk)!},\qquad
\exp(xt+zt^q)=\sum_{n=0}^{\infty}H_n^{(q)}(x,z)\frac{t^n}{n!},
\end{equation}
where $q$ is a positive integer. They possess the operational representation
\begin{equation}\label{1.ghop}
H_n^{(q)}(x,z)=\exp\Big(z\frac{\partial^q}{\partial x^q}\Big)\{x^n\},
\end{equation}
so that they are solutions of the generalized heat equation
$\partial_z F=\partial_x^{\,q}F$ with $F(x,0)=x^n$. They are quasi-monomial under the action of
the operators
\begin{equation}\label{1.ghmp}
\M_H=x+qz\Dx^{\,q-1},\qquad \Pp_H=\Dx .
\end{equation}
For $q=2$ the GHP reduce to the 2-variable Hermite--Kamp\'e de F\'eriet polynomials $H_n(x,z)$
\cite{Appell}, and the classical Hermite polynomials are recovered as
$He_n(x)=H_n(x,-\tfrac12)$ and $H_n(x)=H_n(2x,-1)$.
The 2VTEP and the GHP are linked by the integral representation \cite{DMS}
\begin{equation}\label{1.tegh}
e_n^{(r)}(x,y)=\int_0^\infty e^{-u}H_n^{(r)}(x,yu)\,du,
\end{equation}
which follows from (\ref{1.9}), (\ref{1.12}) and $\int_0^\infty e^{-u}e^{uyt^r}du=(1-yt^r)^{-1}$,
$|yt^r|<1$. Relation (\ref{1.tegh}) already hints that the truncated exponential and Gould--Hopper structures
fit together well; this was one of the things that led us to the present construction.

\medskip
\noindent\textbf{Hybrid families related to Sheffer sequences.}
Replacing $x$ in (\ref{1.6}) by the multiplicative operator (\ref{1.ghmp}), Khan and Riyasat
\cite{KR} introduced the Gould--Hopper--Sheffer polynomials (GHSP) ${}_{H^{(q)}}s_n(x,z)$, defined by
\begin{equation}\label{1.13}
\frac{1}{g(f^{-1}(t))}\exp\big(xf^{-1}(t)+z(f^{-1}(t))^q\big)=\sum_{n=0}^{\infty}{}_{H^{(q)}}s_n(x,z)\frac{t^n}{n!},
\end{equation}
which are quasi-monomial under the action of
$\big(x+qz\Dx^{\,q-1}-g'(\Dx)/g(\Dx)\big)/f'(\Dx)$ and $f(\Dx)$. Similarly, replacing $x$ in
(\ref{1.6}) by the multiplicative operator (\ref{1.10}), Khan et al.\ \cite{KYA} introduced the
2-variable truncated-exponential based Sheffer polynomials (2VTESP) ${}_{e^{(r)}}s_n(x,y)$, defined by
\begin{equation}\label{1.14}
\frac{1}{g(f^{-1}(t))\,\big(1-y(f^{-1}(t))^r\big)}\exp\big(xf^{-1}(t)\big)=\sum_{n=0}^{\infty}{}_{e^{(r)}}s_n(x,y)\frac{t^n}{n!},
\end{equation}
which are quasi-monomial under the action of
$\big(x+r\Y\Dx^{\,r-1}-g'(\Dx)/g(\Dx)\big)/f'(\Dx)$ and $f(\Dx)$, and are connected with the Sheffer
polynomials through the operational rule
${}_{e^{(r)}}s_n(x,y)=\exp\big(\Y\Dx^{\,r}\big)\{s_n(x)\}$.

\medskip
Our starting point was the observation that the two families (\ref{1.13}) and (\ref{1.14}) are
built in exactly the same way, from the Gould--Hopper and the truncated exponential operators
respectively, and that these two operators commute. It is then natural to use both at once. Doing
so gives the 2-variable truncated exponential based Gould--Hopper--Sheffer polynomials (2VTEGHSP),
which contain (\ref{1.13}) and (\ref{1.14}) as special cases, as well as the Sheffer polynomials
themselves and the corresponding Appell-type families.

The paper is organized as follows. Section~2 introduces the 2VTEGHSP and works out their basic
properties within the monomiality framework. Section~3 treats several concrete members: the
Hermite, Laguerre, exponential, Poisson--Charlier, Bernoulli and Euler cases. Section~4 collects
summation formulae, derivative formulae and a recurrence relation. Section~5 contains two
applications, one to the counting of set partitions and one to the zeros of the Hermite and
Laguerre members. Section~6 gives an integral representation and some closing comments.

\section{2-variable truncated exponential based Gould--Hopper--Sheffer polynomials}

To introduce the 2VTEGHSP, denoted by $\eHs_n(x,y,z)$, we first consider as base the
truncated exponential Gould--Hopper polynomials (TEGHP) $\eH_n^{(q)}(x,y,z)$ defined by the
generating function
\begin{equation}\label{2.1}
\frac{e^{xt+zt^q}}{1-yt^r}=\sum_{n=0}^{\infty}\eH_n^{(q)}(x,y,z)\frac{t^n}{n!}.
\end{equation}
In view of (\ref{1.9}) and (\ref{1.12}), we have
\begin{equation}\label{2.2}
\eH_n^{(q)}(x,y,z)=n!\sum_{k=0}^{[n/r]}\frac{y^k\,H^{(q)}_{n-rk}(x,z)}{(n-rk)!}
=n!\sum_{k=0}^{[n/q]}\frac{z^k\,e^{(r)}_{n-qk}(x,y)}{k!\,(n-qk)!}.
\end{equation}

\begin{lemma}\label{L2.1}
The TEGHP $\eH_n^{(q)}(x,y,z)$ are quasi-monomial with respect to the operators
\begin{equation}\label{2.3}
\M_{eH}=x+qz\Dx^{\,q-1}+r\,\Y\Dx^{\,r-1}
\end{equation}
and
\begin{equation}\label{2.4}
\Pp_{eH}=\Dx .
\end{equation}
\end{lemma}

\begin{proof}
Let $G=G(x,y,z;t)$ denote the l.h.s.\ of (\ref{2.1}). Since $\Dx^{\,j}G=t^jG$ and
$\Y G=\dfrac{y}{1-yt^r}\,G$, we find
\[
\M_{eH}\,G=\Big(x+qzt^{q-1}+\frac{ryt^{r-1}}{1-yt^r}\Big)G=\frac{\partial G}{\partial t}.
\]
Using (\ref{2.1}) in both sides and equating the coefficients of like powers of $t$ gives
$\M_{eH}\{\eH_n^{(q)}\}=\eH_{n+1}^{(q)}$. Also $\Dx G=tG$ gives $\Dx\{\eH_n^{(q)}\}=n\,\eH_{n-1}^{(q)}$.
\end{proof}

\begin{theorem}\label{T2.1}
The 2VTEGHSP $\eHs_n(x,y,z)$ are defined by the following generating function:
\begin{equation}\label{2.5}
\frac{1}{g(f^{-1}(t))}\,
\frac{\exp\big(xf^{-1}(t)+z(f^{-1}(t))^q\big)}{1-y(f^{-1}(t))^r}
=\sum_{n=0}^{\infty}\eHs_n(x,y,z)\frac{t^n}{n!},
\end{equation}
or, equivalently
\begin{equation}\label{2.6}
A(t)\,\frac{\exp\big(xH(t)+zH(t)^q\big)}{1-yH(t)^r}
=\sum_{n=0}^{\infty}\eHs_n(x,y,z)\frac{t^n}{n!}.
\end{equation}
\end{theorem}

\begin{proof}
Take the TEGHP $\eH_n^{(q)}(x,y,z)$ as base in generating function (\ref{1.6}) of the Sheffer
sequence $s_n(x)$. Replacing $x$ in the l.h.s.\ of (\ref{1.6}) by the multiplicative operator
$\M_{eH}$ given by (\ref{2.3}) and denoting the resultant polynomials by $\eHs_n(x,y,z)$, we have
\begin{equation}\label{2.7}
\frac{1}{g(f^{-1}(t))}\exp\big(\M_{eH}f^{-1}(t)\big)\{1\}
=\sum_{n=0}^{\infty}\eHs_n(x,y,z)\frac{t^n}{n!}.
\end{equation}
To decouple the exponential operator, let $\Theta=z\Dx^{\,q}+\Y\Dx^{\,r}$. Since
$[\Dx^{\,k},x]=k\Dx^{\,k-1}$, we have $[\Theta,x]=qz\Dx^{\,q-1}+r\Y\Dx^{\,r-1}$, which commutes with
$\Theta$. Therefore
\begin{equation}\label{2.8}
e^{\Theta}\,x\,e^{-\Theta}=x+[\Theta,x]=\M_{eH},
\qquad
\exp(\M_{eH}T)=e^{\Theta}e^{xT}e^{-\Theta}.
\end{equation}
Since $e^{-\Theta}\{1\}=1$ and the two parts of $\Theta$ commute, using (\ref{1.11}) we find
\[
\exp(\M_{eH}T)\{1\}=e^{z\Dx^{q}}e^{\Y\Dx^{r}}e^{xT}
=e^{xT+zT^q}\sum_{k=0}^{\infty}\frac{\Y^k\{1\}}{k!}T^{rk}
=\frac{e^{xT+zT^q}}{1-yT^r}.
\]
Taking $T=f^{-1}(t)$ in (\ref{2.7}), we get assertion (\ref{2.5}). Also, in view of (\ref{1.7}),
generating function (\ref{2.5}) can be expressed equivalently as (\ref{2.6}).
\end{proof}

\begin{remark}
Identity (\ref{2.8}) plays the role of the Crofton-type identity \cite[p.~12]{DOTV} used in
\cite{KYA}; for $z=0$ it reduces to that step.
\end{remark}

Taking $g(t)=1$ (or $A(t)=1$) in (\ref{2.5}) (or (\ref{2.6})), we deduce the following consequence of
Theorem~\ref{T2.1}:

\begin{corollary}\label{C2.1}
The 2-variable truncated exponential based Gould--Hopper--associated Sheffer polynomials (2VTEGHASP)
$\eHas_n(x,y,z)$ are defined by the following generating function:
\begin{equation}\label{2.9}
\frac{\exp\big(xH(t)+zH(t)^q\big)}{1-yH(t)^r}=\sum_{n=0}^{\infty}\eHas_n(x,y,z)\frac{t^n}{n!}.
\end{equation}
\end{corollary}

Next we show that the 2VTEGHSP are quasi-monomial and identify their operators.

\begin{theorem}\label{T2.2}
The polynomials $\eHs_n(x,y,z)$ are quasi-monomial with respect to the following
multiplicative and derivative operators:
\begin{equation}\label{2.10a}
\M_{eHs}=\Big(x+qz\Dx^{\,q-1}+r\,\Y\Dx^{\,r-1}-\frac{g'(\Dx)}{g(\Dx)}\Big)\frac{1}{f'(\Dx)},
\end{equation}
or, equivalently
\begin{equation}\label{2.10b}
\M_{eHs}=\X H'\big(H^{-1}(\Dx)\big)+\frac{A'(H^{-1}(\Dx))}{A(H^{-1}(\Dx))}
\end{equation}
and
\begin{equation}\label{2.11}
\Pp_{eHs}=f(\Dx)=H^{-1}(\Dx),
\end{equation}
respectively.
\end{theorem}

\begin{proof}
Let $T=f^{-1}(t)$ and let $G$ denote the l.h.s.\ of (\ref{2.5}). Since $dT/dt=1/f'(T)$,
differentiating (\ref{2.7}) partially with respect to $t$ gives
\[
\frac{\partial G}{\partial t}=\Big(\M_{eH}-\frac{g'(T)}{g(T)}\Big)\frac{1}{f'(T)}\,G .
\]
Since $\Dx$ commutes with $e^{\Theta}$ and $\Dx e^{xT}=Te^{xT}$, we have $\varphi(T)G=\varphi(\Dx)G$ for
every power series $\varphi$. As $g(t)$ is invertible and $f(t)$ is a delta series,
$g'(T)/g(T)$ and $1/f'(T)$ possess power series expansions; therefore
\[
\Big(\M_{eH}-\frac{g'(\Dx)}{g(\Dx)}\Big)\frac{1}{f'(\Dx)}\sum_{n=0}^{\infty}\eHs_n(x,y,z)\frac{t^n}{n!}
=\sum_{n=0}^{\infty}\eHs_{n+1}(x,y,z)\frac{t^n}{n!}.
\]
Equating the coefficients of like powers of $t$ and using (\ref{2.3}), in view of (\ref{1.1}) we obtain
assertion (\ref{2.10a}). Again, $f(\Dx)G=f(T)G=tG$, which gives
$f(\Dx)\{\eHs_n(x,y,z)\}=n\,\eHs_{n-1}(x,y,z)$; in view of (\ref{1.2}) this yields (\ref{2.11}).
Finally, since $A(f(u))=1/g(u)$ and $H=f^{-1}$, we have $1/f'(\Dx)=H'(H^{-1}(\Dx))$ and
$-g'(\Dx)/\big(g(\Dx)f'(\Dx)\big)=A'(H^{-1}(\Dx))/A(H^{-1}(\Dx))$, which gives (\ref{2.10b}).
\end{proof}

\begin{corollary}\label{C2.2}
The 2VTEGHASP $\eHas_n(x,y,z)$ are quasi-monomial with respect to the operators
\begin{equation}\label{2.12}
\M_{eH\mathfrak s}=\X\frac{1}{f'(\Dx)}=\X H'\big(H^{-1}(\Dx)\big),
\end{equation}
\begin{equation}\label{2.12b}
\Pp_{eH\mathfrak s}=f(\Dx)=H^{-1}(\Dx).
\end{equation}
\end{corollary}

\begin{theorem}\label{T2.3}
The 2VTEGHSP $\eHs_n(x,y,z)$ satisfy the following differential equation:
\begin{equation}\label{2.13a}
\Big[\Big(x+qz\Dx^{\,q-1}+r\,\Y\Dx^{\,r-1}-\frac{g'(\Dx)}{g(\Dx)}\Big)\frac{f(\Dx)}{f'(\Dx)}-n\Big]\eHs_n(x,y,z)=0,
\end{equation}
or, equivalently
\begin{equation}\label{2.13b}
\begin{split}
\Big[\X H'\big(H^{-1}(\Dx)\big)H^{-1}(\Dx)&+\frac{A'(H^{-1}(\Dx))}{A(H^{-1}(\Dx))}H^{-1}(\Dx)-n\Big]\\
&\times\eHs_n(x,y,z)=0.
\end{split}
\end{equation}
\end{theorem}

\begin{proof}
Using expressions (\ref{2.10a}) and (\ref{2.11}) (or (\ref{2.10b}) and (\ref{2.11})) in
(\ref{1.3}), and noting that $1/f'(\Dx)$ and $f(\Dx)$ commute, we arrive at the assertions.
\end{proof}

\begin{corollary}\label{C2.3}
The 2VTEGHASP $\eHas_n(x,y,z)$ satisfy the differential equation
\begin{equation}\label{2.14}
\Big[\X\frac{f(\Dx)}{f'(\Dx)}-n\Big]\eHas_n(x,y,z)=0.
\end{equation}
\end{corollary}

The following result, which we use throughout Sections~3--5, expresses the 2VTEGHSP directly in
terms of the Sheffer polynomials.

\begin{theorem}\label{T2.4}
The following operational connection between the 2VTEGHSP $\eHs_n(x,y,z)$ and the Sheffer
polynomials $s_n(x)$ holds true:
\begin{equation}\label{2.15}
\eHs_n(x,y,z)=\exp\big(z\Dx^{\,q}+\Y\Dx^{\,r}\big)\{s_n(x)\}.
\end{equation}
\end{theorem}

\begin{proof}
Operating $e^{\Theta}$ on both sides of (\ref{1.6}) and proceeding as in the proof of
Theorem~\ref{T2.1}, the l.h.s.\ becomes the l.h.s.\ of (\ref{2.5}). Equating the coefficients of like
powers of $t$, we get assertion (\ref{2.15}).
\end{proof}

\begin{remark}\label{R2.5}
Since the two parts of the exponent in (\ref{2.15}) commute, in view of (\ref{1.13}) and
(\ref{1.14}) we obtain the operational connections of the 2VTEGHSP with the GHSP and the 2VTESP:
\begin{equation}\label{2.16}
\eHs_n(x,y,z)=\exp\big(\Y\Dx^{\,r}\big)\{{}_{H^{(q)}}s_n(x,z)\}
=\exp\big(z\Dx^{\,q}\big)\{{}_{e^{(r)}}s_n(x,y)\}.
\end{equation}
Also, in view of (\ref{1.6}) and (\ref{2.7}), we have the operational correspondence
\begin{equation}\label{2.17}
\eHs_n(x,y,z)=s_n\big(x+qz\Dx^{\,q-1}+r\,\Y\Dx^{\,r-1}\big)\{1\}.
\end{equation}
\end{remark}

\begin{remark}\label{R2.6}
Expanding the exponentials in (\ref{2.15}) and (\ref{2.16}) and using (\ref{1.11}), we obtain the
following explicit representations, which are finite sums since $s_n(x)$ is of degree $n$:
\begin{equation}\label{2.18}
\eHs_n(x,y,z)=\sum_{k=0}^{[n/r]}y^k\Dx^{\,rk}\{{}_{H^{(q)}}s_n(x,z)\}
=\sum_{j=0}^{[n/q]}\frac{z^j}{j!}\Dx^{\,qj}\{{}_{e^{(r)}}s_n(x,y)\}
=\sum_{qj+rk\le n}\frac{z^jy^k}{j!}\Dx^{\,qj+rk}\{s_n(x)\}.
\end{equation}
\end{remark}

\begin{remark}\label{R2.7}
Differentiating (\ref{2.6}) partially with respect to $z$ and $y$, we find that the 2VTEGHSP
satisfy the partial differential equations
\begin{equation}\label{2.19}
\frac{\partial}{\partial z}\eHs_n(x,y,z)=\frac{\partial^{q}}{\partial x^{q}}\eHs_n(x,y,z),
\qquad
\big(1-y\Dx^{\,r}\big)\frac{\partial}{\partial y}\eHs_n(x,y,z)=\frac{\partial^{r}}{\partial x^{r}}\eHs_n(x,y,z),
\end{equation}
under the initial conditions
\begin{equation}\label{2.20}
\eHs_n(x,0,0)=s_n(x),\qquad \eHs_n(x,y,0)={}_{e^{(r)}}s_n(x,y),\qquad \eHs_n(x,0,z)={}_{H^{(q)}}s_n(x,z).
\end{equation}
\end{remark}

\begin{remark}\label{R2.scale}
With the help of the substitutions $X=mx$, for which $\Dx=mD_X$, and $Y=m^ry$, for which
$\Y m^r=(YD_YY)$, the operational rule (\ref{2.15}) takes the following generalized form:
\begin{equation}\label{2.scale}
\eHs_n\big(mx,\,m^ry,\,m^qz\big)=\exp\big(z\Dx^{\,q}+\Y\Dx^{\,r}\big)\{s_n(mx)\},
\end{equation}
which for $z=0$ reduces to the corresponding rule for the 2VTESP given in \cite{KYA}.
\end{remark}

\begin{remark}
The operators (\ref{2.10a}) and (\ref{2.11}) satisfy the commutation relation (\ref{1.comm}). Indeed,
by (\ref{2.8}), $\M_{eHs}=e^{\Theta}\M_se^{-\Theta}$ and $\Pp_{eHs}=e^{\Theta}\Pp_se^{-\Theta}$, where
$\M_s$, $\Pp_s$ are the Sheffer operators (\ref{1.8}); since conjugation preserves commutators,
$[\Pp_{eHs},\M_{eHs}]=e^{\Theta}[\Pp_s,\M_s]e^{-\Theta}=\hat 1$. The same argument gives a second proof
of Theorem~\ref{T2.2}.
\end{remark}

By making use of the special cases (\ref{1.tesp}) of the 2VTEP and of the Hermite--Kamp\'e de
F\'eriet case $q=2$ of the GHP, we can introduce new families associated with the Sheffer
polynomials. Taking suitable values of the parameters and variables in (\ref{2.5}), we obtain the
following generating functions:
\begin{align}
\frac{1}{g(f^{-1}(t))}\,\frac{\exp\big(xf^{-1}(t)+z(f^{-1}(t))^2\big)}{1-y(f^{-1}(t))^r}
&=\sum_{n=0}^{\infty}{}_{e^{(r)}H}s_n(x,y,z)\frac{t^n}{n!}\qquad(q=2),\label{2.sp1}\\
\frac{1}{g(f^{-1}(t))}\,\frac{\exp\big(xf^{-1}(t)+z(f^{-1}(t))^q\big)}{1-y(f^{-1}(t))^2}
&=\sum_{n=0}^{\infty}{}_{[2]eH^{(q)}}s_n(x,y,z)\frac{t^n}{n!}\qquad(r=2),\label{2.sp2}\\
\frac{1}{g(f^{-1}(t))}\,\frac{\exp\big(xf^{-1}(t)+z(f^{-1}(t))^q\big)}{1-(f^{-1}(t))^r}
&=\sum_{n=0}^{\infty}{}_{[r]eH^{(q)}}s_n(x,z)\frac{t^n}{n!}\qquad(y=1),\label{2.sp3}\\
\frac{1}{g(f^{-1}(t))}\,\frac{\exp\big(xf^{-1}(t)+z(f^{-1}(t))^q\big)}{1-f^{-1}(t)}
&=\sum_{n=0}^{\infty}{}_{eH^{(q)}}s_n(x,z)\frac{t^n}{n!}\qquad(r=1,\ y=1).\label{2.sp4}
\end{align}
These are, respectively, the truncated exponential based Hermite--Kamp\'e de F\'eriet--Sheffer
polynomials, the 2-variable truncated exponential of order 2 based Gould--Hopper--Sheffer
polynomials, the higher-order truncated exponential based Gould--Hopper--Sheffer polynomials and
the truncated exponential based Gould--Hopper--Sheffer polynomials. Their operators, differential
equations and operational rules follow from Theorems~\ref{T2.2}--\ref{T2.4} by the same
substitutions.

Further, for $f(t)=t$ (or $H(t)=t$), the Sheffer polynomials reduce to the Appell polynomials, and
the 2VTEGHSP reduce to the 2-variable truncated exponential based Gould--Hopper--Appell polynomials
(2VTEGHAP). We obtain the following consequence of Theorems~\ref{T2.1}--\ref{T2.4}:

\begin{corollary}\label{C2.Appell}
The 2VTEGHAP ${}_{e^{(r)}H^{(q)}}A_n(x,y,z)$ are defined by the generating function
\begin{equation}\label{2.ap1}
A(t)\,\frac{e^{xt+zt^q}}{1-yt^r}=\sum_{n=0}^{\infty}{}_{e^{(r)}H^{(q)}}A_n(x,y,z)\frac{t^n}{n!},
\end{equation}
are quasi-monomial with respect to the operators
\begin{equation}\label{2.ap2}
\M_{eHA}=x+qz\Dx^{\,q-1}+r\,\Y\Dx^{\,r-1}+\frac{A'(\Dx)}{A(\Dx)},\qquad \Pp_{eHA}=\Dx,
\end{equation}
satisfy the differential equation
\begin{equation}\label{2.ap3}
\Big[x\Dx+qz\Dx^{\,q}+r\,\Y\Dx^{\,r}+\frac{A'(\Dx)}{A(\Dx)}\Dx-n\Big]{}_{e^{(r)}H^{(q)}}A_n(x,y,z)=0,
\end{equation}
and are given by the operational rule
\begin{equation}\label{2.ap4}
{}_{e^{(r)}H^{(q)}}A_n(x,y,z)=\exp\big(z\Dx^{\,q}+\Y\Dx^{\,r}\big)\{A_n(x)\}.
\end{equation}
\end{corollary}

\begin{remark}
For $A(t)=1$, the 2VTEGHAP reduce to the TEGHP (\ref{2.1}); for $z=0$, they reduce to the
2-variable truncated-exponential based Appell polynomials, and for $y=0$, to the Gould--Hopper--Appell
polynomials. The Bernoulli and Euler members of this subfamily are studied in Example~\ref{Ex3.5}.
\end{remark}

\section{Examples and applications}

Every Sheffer (or associated Sheffer) sequence gives rise to a member of the 2VTEGHSP (or
2VTEGHASP) family: one simply puts the corresponding $A(t)$ and $H(t)$ into (\ref{2.6}) (or
(\ref{2.9})), and Theorems~\ref{T2.2}--\ref{T2.4} then supply the operators, the differential
equation and the operational rule. Identities are transferred with the help of the following
operation:

\smallskip
\noindent(O$'$): Operating $\exp\big(z\Dx^{\,q}+\Y\Dx^{\,r}\big)$ on both sides of a given result.
\smallskip

\noindent Operation (O$'$) commutes with $\Dx$ and with translations in $x$; for $z=0$ it reduces to the
operation (O) used in \cite{KYA}.

\begin{example}[Generalized Hermite polynomials]
Taking $A(t)=e^{-t^m}$ and $H(t)=\nu t$, that is, when the Sheffer polynomials $s_n(x)$ reduce to
the generalized Hermite polynomials $H_{n,m,\nu}(x)$ \cite{Lahiri}, in (\ref{2.6}), we find that the
2-variable truncated exponential based Gould--Hopper--generalized Hermite polynomials
$\eH_{n,m,\nu}(x,y,z)$ are defined by the generating function
\begin{equation}\label{3.1}
\frac{\exp\big(\nu xt+z\nu^qt^q-t^m\big)}{1-y\nu^rt^r}=\sum_{n=0}^{\infty}\eH_{n,m,\nu}(x,y,z)\frac{t^n}{n!}.
\end{equation}
Here $H^{-1}(\Dx)=\Dx/\nu$, $H'=\nu$ and $A'(t)/A(t)=-mt^{m-1}$. From (\ref{2.10b}) and (\ref{2.11}),
these polynomials are quasi-monomial with respect to the operators
\begin{equation}\label{3.2}
\M_{eH}=\nu\X-\frac{m}{\nu^{m-1}}\Dx^{\,m-1},\qquad \Pp_{eH}=\frac{\Dx}{\nu}.
\end{equation}
From (\ref{2.13b}) they satisfy the differential equation
\begin{equation}\label{3.3}
\Big[\X\Dx-\frac{m}{\nu^{m}}\Dx^{\,m}-n\Big]\eH_{n,m,\nu}(x,y,z)=0,
\end{equation}
and from (\ref{2.15}) we arrive at the operational representation
\begin{equation}\label{3.4}
\eH_{n,m,\nu}(x,y,z)=\exp\big(z\Dx^{\,q}+\Y\Dx^{\,r}\big)\{H_{n,m,\nu}(x)\}.
\end{equation}
Expanding (\ref{3.1}), we obtain the explicit form
\begin{equation}\label{3.5}
\eH_{n,m,\nu}(x,y,z)=n!\sum_{mk+qj+rl\le n}
\frac{(-1)^k\,z^j\,y^l\,\nu^{qj+rl}\,(\nu x)^{n-mk-qj-rl}}{k!\,j!\,(n-mk-qj-rl)!}.
\end{equation}
From (\ref{3.1}) with $y=z=0$ we have
$H_{n,m,\nu}(x+w)=\sum_{k=0}^{n}\binom nk H_{k,m,\nu}(x)(\nu w)^{n-k}$. Performing operation (O$'$) on
this identity and using (\ref{3.4}), we get the addition formula
\begin{equation}\label{3.6}
\eH_{n,m,\nu}(x+w,y,z)=\sum_{k=0}^{n}\binom nk\,\eH_{k,m,\nu}(x,y,z)\,(\nu w)^{n-k}.
\end{equation}
Also, since $\Dx H_{n,m,\nu}(x)=\nu n\,H_{n-1,m,\nu}(x)$, operation (O$'$) gives
\begin{equation}\label{3.7}
\frac{\partial}{\partial x}\eH_{n,m,\nu}(x,y,z)=\nu n\,\eH_{n-1,m,\nu}(x,y,z).
\end{equation}
\end{example}

\begin{example}[Generalized Laguerre polynomials]
Taking $A(t)=(1-t)^{-\alpha-1}$ and $H(t)=\frac{t}{t-1}$, that is, when the Sheffer polynomials
$s_n(x)$ reduce to $n!L_n^{(\alpha)}(x)$ \cite{Rainville,Roman}, in (\ref{2.6}), we find that the
2-variable truncated exponential based Gould--Hopper--generalized Laguerre polynomials
${}_{e^{(r)}H^{(q)}}L_n^{(\alpha)}(x,y,z)$ (written ${}_{eH}L_n^{(\alpha)}$ for brevity) are defined
by the generating function
\begin{equation}\label{3.8}
(1-t)^{-\alpha-1}\,\frac{\exp\Big(\dfrac{xt}{t-1}+z\Big(\dfrac{t}{t-1}\Big)^q\Big)}{1-y\Big(\dfrac{t}{t-1}\Big)^r}
=\sum_{n=0}^{\infty}{}_{eH}L_n^{(\alpha)}(x,y,z)\,t^n.
\end{equation}
Here $H^{-1}(\Dx)=\frac{\Dx}{\Dx-1}$, $H'(H^{-1}(\Dx))=-(\Dx-1)^2$ and
$A'(H^{-1}(\Dx))/A(H^{-1}(\Dx))=(\alpha+1)(1-\Dx)$. From (\ref{2.10b}) and (\ref{2.11}), these
polynomials are quasi-monomial with respect to the operators
\begin{equation}\label{3.9}
\M_{eL}=-\X(\Dx-1)^2+(\alpha+1)(1-\Dx),\qquad \Pp_{eL}=\frac{\Dx}{\Dx-1}.
\end{equation}
From (\ref{2.13b}) they satisfy the differential equation
\begin{equation}\label{3.10}
\Big[\X(1-\Dx)\Dx-(\alpha+1)\Dx-n\Big]{}_{eH}L_n^{(\alpha)}(x,y,z)=0,
\end{equation}
which for $y=z=0$ reduces to the classical Laguerre equation
$xL''+(\alpha+1-x)L'+nL=0$. From (\ref{2.15}) we obtain the operational representation
\begin{equation}\label{3.11}
{}_{eH}L_n^{(\alpha)}(x,y,z)=\exp\big(z\Dx^{\,q}+\Y\Dx^{\,r}\big)\{L_n^{(\alpha)}(x)\},
\end{equation}
and by (\ref{2.18}) the explicit form
\begin{equation}\label{3.12}
{}_{eH}L_n^{(\alpha)}(x,y,z)=\sum_{k=0}^{n}(-1)^k\binom{n+\alpha}{n-k}\sum_{qj+rl\le k}
\frac{z^j\,y^l\,x^{k-qj-rl}}{j!\,(k-qj-rl)!}.
\end{equation}

First, we recall the addition formula for the generalized Laguerre polynomials
\cite[p.~110]{Roman}:
\begin{equation}\label{3.13}
L_n^{(\alpha+\beta+1)}(x+w)=\sum_{k=0}^{n}L_k^{(\alpha)}(x)\,L_{n-k}^{(\beta)}(w).
\end{equation}
Performing operation (O$'$) on (\ref{3.13}) and using (\ref{3.11}), we arrive at
\begin{equation}\label{3.14}
{}_{eH}L_n^{(\alpha+\beta+1)}(x+w,y,z)=\sum_{k=0}^{n}{}_{eH}L_k^{(\alpha)}(x,y,z)\,L_{n-k}^{(\beta)}(w).
\end{equation}
Taking $\alpha=\beta=0$ and $\beta=-\alpha-1$ in (\ref{3.14}), we get, respectively,
\begin{equation}\label{3.15}
{}_{eH}L_n^{(1)}(x+w,y,z)=\sum_{k=0}^{n}{}_{eH}L_k(x,y,z)\,L_{n-k}(w),
\qquad
{}_{eH}L_n(x+w,y,z)=\sum_{k=0}^{n}{}_{eH}L_k^{(\alpha)}(x,y,z)\,L_{n-k}^{(-\alpha-1)}(w).
\end{equation}
Similarly, consider the functional equation \cite[p.~209]{Rainville}
\begin{equation}\label{3.16}
L_n^{(\alpha)}(wx)=\sum_{k=0}^{n}\frac{(1+\alpha)_n(1-w)^{n-k}w^k}{(n-k)!\,(1+\alpha)_k}L_k^{(\alpha)}(x).
\end{equation}
With $X=wx$ we have $\Dx=wD_X$, and with $Y=w^ry$ we have $\Y w^r=(YD_YY)$. Hence performing
operation (O$'$) on (\ref{3.16}), we obtain
\begin{equation}\label{3.17}
{}_{eH}L_n^{(\alpha)}\big(wx,w^ry,w^qz\big)=\sum_{k=0}^{n}\frac{(1+\alpha)_n(1-w)^{n-k}w^k}{(n-k)!\,(1+\alpha)_k}\,{}_{eH}L_k^{(\alpha)}(x,y,z),
\end{equation}
which for $\alpha=0$ becomes
\begin{equation}\label{3.18}
{}_{eH}L_n\big(wx,w^ry,w^qz\big)=\sum_{k=0}^{n}\binom nk(1-w)^{n-k}w^k\,{}_{eH}L_k(x,y,z).
\end{equation}
Finally, since $\Dx L_n^{(\alpha)}(x)=-L_{n-1}^{(\alpha+1)}(x)$, operation (O$'$) gives
\begin{equation}\label{3.19}
\frac{\partial}{\partial x}{}_{eH}L_n^{(\alpha)}(x,y,z)=-\,{}_{eH}L_{n-1}^{(\alpha+1)}(x,y,z).
\end{equation}
\end{example}

\begin{example}[Exponential polynomials]
Taking $A(t)=1$ and $H(t)=e^t-1$, that is, when the associated Sheffer polynomials reduce to the
exponential polynomials $\varphi_n(x)=\sum_{k=0}^{n}S(n,k)x^k$ \cite{Bell}, where $S(n,k)$ are the
Stirling numbers of the second kind, in (\ref{2.9}), we find that the 2-variable truncated
exponential based Gould--Hopper--exponential polynomials ${}_{eH}\varphi_n(x,y,z)$ are defined by
\begin{equation}\label{3.20}
\frac{\exp\big(x(e^t-1)+z(e^t-1)^q\big)}{1-y(e^t-1)^r}=\sum_{n=0}^{\infty}{}_{eH}\varphi_n(x,y,z)\frac{t^n}{n!}.
\end{equation}
Since $H^{-1}(\Dx)=\ln(1+\Dx)$ and $H'(H^{-1}(\Dx))=1+\Dx$, Corollaries~\ref{C2.2}, \ref{C2.3} and
Theorem~\ref{T2.4} give
\begin{equation}\label{3.21}
\M_{e\varphi}=\X(1+\Dx),\qquad \Pp_{e\varphi}=\ln(1+\Dx),
\end{equation}
\begin{equation}\label{3.22}
\Big[\X(1+\Dx)\ln(1+\Dx)-n\Big]{}_{eH}\varphi_n(x,y,z)=0,
\end{equation}
\begin{equation}\label{3.22b}
{}_{eH}\varphi_n(x,y,z)=\exp\big(z\Dx^{\,q}+\Y\Dx^{\,r}\big)\{\varphi_n(x)\},
\end{equation}
and by (\ref{2.18}),
\begin{equation}\label{3.23}
{}_{eH}\varphi_n(x,y,z)=\sum_{k=0}^{n}S(n,k)\sum_{qj+rl\le k}\frac{k!\,z^j\,y^l\,x^{k-qj-rl}}{j!\,(k-qj-rl)!}.
\end{equation}
\end{example}

\begin{example}[Poisson--Charlier polynomials]\label{Ex3.4}
Taking $A(t)=e^{-t}$ and $H(t)=\ln\big(1+\frac ta\big)$, $a>0$, that is, when the Sheffer polynomials
reduce to the Poisson--Charlier polynomials $c_n(x;a)$ (Table~\ref{tabS}(IV)), in (\ref{2.6}), we
find that the 2-variable truncated exponential based Gould--Hopper--Poisson--Charlier polynomials
${}_{eH}c_n(x,y,z;a)$ are defined by the generating function
\begin{equation}\label{3.pc1}
e^{-t}\Big(1+\frac ta\Big)^x\,\frac{\exp\big(z\ln^q(1+\frac ta)\big)}{1-y\ln^r(1+\frac ta)}
=\sum_{n=0}^{\infty}{}_{eH}c_n(x,y,z;a)\frac{t^n}{n!}.
\end{equation}
Here $H^{-1}(\Dx)=a(e^{\Dx}-1)$, $H'(H^{-1}(\Dx))=\frac1ae^{-\Dx}$ and $A'/A=-1$. From (\ref{2.10b}) and
(\ref{2.11}), these polynomials are quasi-monomial with respect to the operators
\begin{equation}\label{3.pc2}
\M_{ec}=\frac1a\X e^{-\Dx}-1,\qquad \Pp_{ec}=a\big(e^{\Dx}-1\big),
\end{equation}
and from (\ref{2.13b}) they satisfy the differential-difference equation
\begin{equation}\label{3.pc3}
\Big[\X\big(1-e^{-\Dx}\big)-a\big(e^{\Dx}-1\big)-n\Big]{}_{eH}c_n(x,y,z;a)=0 .
\end{equation}
Since $e^{\pm\Dx}$ acts as the shift $x\mapsto x\pm1$, for $y=z=0$ equation (\ref{3.pc3}) reduces to the
classical difference equation
$x\big(c_n(x)-c_n(x-1)\big)-a\big(c_n(x+1)-c_n(x)\big)=n\,c_n(x)$ of the Charlier polynomials. From
(\ref{2.15}), we arrive at the operational representation
\begin{equation}\label{3.pc4}
{}_{eH}c_n(x,y,z;a)=\exp\big(z\Dx^{\,q}+\Y\Dx^{\,r}\big)\{c_n(x;a)\}.
\end{equation}
The associated Sheffer sequence for $H(t)=\ln(1+\frac ta)$ is $a^{-n}(w)_n$, where
$(w)_n=w(w-1)\cdots(w-n+1)$ is the falling factorial, since $(1+\frac ta)^w=\sum_n a^{-n}(w)_n\frac{t^n}{n!}$.
Hence, by the Sheffer identity (\ref{1.sid}), $c_n(x+w;a)=\sum_{k=0}^{n}\binom nk a^{k-n}(w)_{n-k}\,c_k(x;a)$.
Performing operation (O$'$) on this identity, we get the addition formula
\begin{equation}\label{3.pc5}
{}_{eH}c_n(x+w,y,z;a)=\sum_{k=0}^{n}\binom nk a^{k-n}(w)_{n-k}\;{}_{eH}c_k(x,y,z;a).
\end{equation}
\end{example}

\begin{example}[Bernoulli and Euler polynomials]\label{Ex3.5}
Taking $A(t)=\frac{t}{e^t-1}$ and $A(t)=\frac{2}{e^t+1}$ in (\ref{2.ap1}), that is, when the Appell
polynomials reduce to the Bernoulli polynomials $B_n(x)$ and the Euler polynomials $E_n(x)$, we find
that the 2-variable truncated exponential based Gould--Hopper--Bernoulli polynomials
${}_{eH}B_n(x,y,z)$ and --Euler polynomials ${}_{eH}E_n(x,y,z)$ are defined by
\begin{equation}\label{3.be1}
\frac{t}{e^t-1}\,\frac{e^{xt+zt^q}}{1-yt^r}=\sum_{n=0}^{\infty}{}_{eH}B_n(x,y,z)\frac{t^n}{n!},
\qquad
\frac{2}{e^t+1}\,\frac{e^{xt+zt^q}}{1-yt^r}=\sum_{n=0}^{\infty}{}_{eH}E_n(x,y,z)\frac{t^n}{n!}.
\end{equation}
Since $A'(t)/A(t)=\frac{e^t-1-te^t}{t(e^t-1)}$ and $A'(t)/A(t)=-\frac{e^t}{e^t+1}$, respectively,
Corollary~\ref{C2.Appell} gives the operators
\begin{equation}\label{3.be2}
\M_{eB}=\X+\frac{e^{\Dx}-1-\Dx e^{\Dx}}{\Dx\,(e^{\Dx}-1)},\qquad \Pp_{eB}=\Dx,
\end{equation}
\begin{equation}\label{3.be2b}
\M_{eE}=\X-\frac{e^{\Dx}}{e^{\Dx}+1},\qquad \Pp_{eE}=\Dx,
\end{equation}
the differential equations
\begin{equation}\label{3.be3}
\Big[\X\Dx+\frac{e^{\Dx}-1-\Dx e^{\Dx}}{e^{\Dx}-1}-n\Big]{}_{eH}B_n(x,y,z)=0,
\end{equation}
\begin{equation}\label{3.be3b}
\Big[\X\Dx-\frac{\Dx e^{\Dx}}{e^{\Dx}+1}-n\Big]{}_{eH}E_n(x,y,z)=0,
\end{equation}
and the operational representations
${}_{eH}B_n(x,y,z)=\exp\big(z\Dx^{\,q}+\Y\Dx^{\,r}\big)\{B_n(x)\}$ and
${}_{eH}E_n(x,y,z)=\exp\big(z\Dx^{\,q}+\Y\Dx^{\,r}\big)\{E_n(x)\}$.

Next, we recall the difference equations $B_n(x+1)-B_n(x)=nx^{n-1}$ and $E_n(x+1)+E_n(x)=2x^n$.
Performing operation (O$'$) on them and noting that, by (\ref{2.1}) and (\ref{2.15}) with $s_n(x)=x^n$,
$\exp\big(z\Dx^{\,q}+\Y\Dx^{\,r}\big)\{x^n\}=\eH_n^{(q)}(x,y,z)$, we obtain
\begin{equation}\label{3.be4}
{}_{eH}B_n(x+1,y,z)-{}_{eH}B_n(x,y,z)=n\,\eH^{(q)}_{n-1}(x,y,z),
\end{equation}
\begin{equation}\label{3.be4b}
{}_{eH}E_n(x+1,y,z)+{}_{eH}E_n(x,y,z)=2\,\eH^{(q)}_{n}(x,y,z).
\end{equation}
Summing the first relation over $x=0,1,\dots,N-1$, we obtain the following generalization of the
classical formula for sums of powers:
\begin{equation}\label{3.be5}
\sum_{k=0}^{N-1}\eH^{(q)}_{n}(k,y,z)=\frac{{}_{eH}B_{n+1}(N,y,z)-{}_{eH}B_{n+1}(0,y,z)}{n+1},
\end{equation}
which for $y=z=0$ reduces to $\sum_{k=0}^{N-1}k^n=\frac{B_{n+1}(N)-B_{n+1}}{n+1}$. Also, since the
associated sequence of an Appell family is $x^n$, Theorem~\ref{T4.1} below gives
${}_{eH}B_n(x+w,y,z)=\sum_{k=0}^{n}\binom nk{}_{eH}B_k(x,y,z)w^{n-k}$, and similarly for ${}_{eH}E_n$.
\end{example}

In Table~\ref{tab1}, we list the generating functions of some further members of the 2VTEGHSP
family, obtained from (\ref{2.6}) or (\ref{2.9}).

\begin{table}[ht]
\centering\small
\caption{Some members of the 2VTEGHSP family.}\label{tab1}
\renewcommand{\arraystretch}{1.9}
\begin{tabular}{@{}l l l l@{}}
\hline
Sheffer member & $A(t)$ & $H(t)$ & Generating function of the new member\\
\hline
Actuarial $a_n^{(\beta)}(x)$ & $e^{\beta t}$ & $1-e^t$ &
$\dfrac{\exp\big(\beta t+x(1-e^t)+z(1-e^t)^q\big)}{1-y(1-e^t)^r}$\\
Bernoulli 2nd kind $b_n(x)$ & $\frac{t}{\ln(1+t)}$ & $\ln(1+t)$ &
$\dfrac{t\,(1+t)^x\exp\big(z\ln^q(1+t)\big)}{\ln(1+t)\,\big(1-y\ln^r(1+t)\big)}$\\
Mittag-Leffler $M_n(x)$ & $1$ & $\ln\frac{1+t}{1-t}$ &
$\dfrac{(\frac{1+t}{1-t})^x\exp\big(z\ln^q\frac{1+t}{1-t}\big)}{1-y\ln^r\frac{1+t}{1-t}}$\\
Lower factorial $(x)_n$ & $1$ & $\ln(1+t)$ &
$\dfrac{(1+t)^x\exp\big(z\ln^q(1+t)\big)}{1-y\ln^r(1+t)}$\\
\hline
\end{tabular}
\end{table}

The pattern in these examples is always the same: take an identity for a Sheffer family, apply
(O$'$), and read off the corresponding identity for the new family. Many more results can be
obtained in this way than we have room to record here.

\section{Summation formulae and recurrence relations}

This section is devoted to summation formulae, derivative formulae and a recurrence relation. Most
of them come from simple manipulations of the generating function (\ref{2.6}). Throughout, we write
\begin{equation}\label{4.0}
A(t)=\sum_{k=0}^{\infty}A_k\frac{t^k}{k!},\qquad
H(t)=\sum_{k=1}^{\infty}H_k\frac{t^k}{k!},\qquad
H(t)^q=\sum_{k=q}^{\infty}H_k^{[q]}\frac{t^k}{k!},
\end{equation}
and $\mathfrak s_n(x)$ denotes the associated Sheffer sequence for the same $f(t)$, so that
$\exp\big(xH(t)\big)=\sum_{n=0}^{\infty}\mathfrak s_n(x)\frac{t^n}{n!}$.

\begin{theorem}\label{T4.1}
The 2VTEGHSP $\eHs_n(x,y,z)$ satisfy the addition formula
\begin{equation}\label{4.1a}
\eHs_n(x+w,y,z)=\sum_{k=0}^{n}\binom nk\,\eHs_k(x,y,z)\,\mathfrak s_{n-k}(w).
\end{equation}
\end{theorem}

\begin{proof}
Replacing $x$ by $x+w$ in (\ref{2.6}) and writing
$e^{(x+w)H(t)}=e^{xH(t)}e^{wH(t)}$, we have
\[
\sum_{n=0}^{\infty}\eHs_n(x+w,y,z)\frac{t^n}{n!}
=\Big(\sum_{k=0}^{\infty}\eHs_k(x,y,z)\frac{t^k}{k!}\Big)
\Big(\sum_{j=0}^{\infty}\mathfrak s_j(w)\frac{t^j}{j!}\Big).
\]
Applying the Cauchy product rule and equating the coefficients of like powers of $t$, we arrive at
(\ref{4.1a}).
\end{proof}

\begin{remark}
Assertion (\ref{4.1a}) can also be obtained by performing operation (O$'$) on the Sheffer identity
(\ref{1.sid}). For the Laguerre case of Example~3.2, the associated sequence is
$\mathfrak s_n(w)=n!L_n^{(-1)}(w)$, and (\ref{4.1a}) reduces to (\ref{3.14}) with $\beta=-1$.
\end{remark}

\begin{theorem}\label{T4.2}
The 2VTEGHSP $\eHs_n(x,y,z)$ and the 2VTEGHASP $\eHas_n(x,y,z)$ are related by
\begin{equation}\label{4.2a}
\eHs_n(x,y,z)=\sum_{k=0}^{n}\binom nk A_{n-k}\,\eHas_k(x,y,z).
\end{equation}
\end{theorem}

\begin{proof}
In view of (\ref{2.6}) and (\ref{2.9}), the generating function of $\eHs_n(x,y,z)$ is $A(t)$ times
that of $\eHas_n(x,y,z)$. Using (\ref{4.0}) and the Cauchy product rule, we get (\ref{4.2a}).
\end{proof}

For example, in the Laguerre case $A_k=(\alpha+1)_k$ and $\eHas_k=k!\,{}_{eH}L_k^{(-1)}$, so that
(\ref{4.2a}) gives
\begin{equation}\label{4.2b}
{}_{eH}L_n^{(\alpha)}(x,y,z)=\sum_{k=0}^{n}\frac{(\alpha+1)_{n-k}}{(n-k)!}\,{}_{eH}L_k^{(-1)}(x,y,z).
\end{equation}

\begin{theorem}\label{T4.3}
The 2VTEGHSP $\eHs_n(x,y,z)$ satisfy the following relations with the GHSP:
\begin{equation}\label{4.3a}
\eHs_n(x,y,z)-y\frac{\partial^{r}}{\partial x^{r}}\eHs_n(x,y,z)={}_{H^{(q)}}s_n(x,z),
\end{equation}
and the following shift formula in $z$:
\begin{equation}\label{4.3b}
\eHs_n(x,y,z+v)=\sum_{j=0}^{[n/q]}\frac{v^j}{j!}\frac{\partial^{qj}}{\partial x^{qj}}\eHs_n(x,y,z).
\end{equation}
\end{theorem}

\begin{proof}
Since $\Dx^{\,r}$ acts on the l.h.s.\ of (\ref{2.5}) as multiplication by $(f^{-1}(t))^r$, the
operator $(1-y\Dx^{\,r})$ removes the factor $\big(1-y(f^{-1}(t))^r\big)^{-1}$; in view of
(\ref{1.13}), this gives (\ref{4.3a}). Again, replacing $z$ by $z+v$ in (\ref{2.5}) and using
$\exp\big(v(f^{-1}(t))^q\big)=\exp(v\Dx^{\,q})$ acting on the generating function, we obtain
$\eHs_n(x,y,z+v)=\exp(v\Dx^{\,q})\{\eHs_n(x,y,z)\}$, which, on expanding the exponential, gives
(\ref{4.3b}); the sum is finite since $\eHs_n$ is of degree $n$ in $x$.
\end{proof}

Relation (\ref{4.3a}) inverts the first sum in (\ref{2.18}): it expresses the GHSP as a
two-term combination of the 2VTEGHSP, while (\ref{2.18}) expresses the 2VTEGHSP as a finite series
of derivatives of the GHSP.

\begin{theorem}\label{T4.4}
The 2VTEGHSP $\eHs_n(x,y,z)$ satisfy the derivative formulae
\begin{equation}\label{4.4a}
\frac{\partial}{\partial x}\eHs_n(x,y,z)=\sum_{k=0}^{n-1}\binom nk H_{n-k}\,\eHs_k(x,y,z),
\end{equation}
\begin{equation}\label{4.4b}
\frac{\partial}{\partial z}\eHs_n(x,y,z)=\sum_{k=0}^{n-q}\binom nk H^{[q]}_{n-k}\,\eHs_k(x,y,z),
\end{equation}
and the lowering relation
\begin{equation}\label{4.4c}
f(\Dx)\{\eHs_n(x,y,z)\}=n\,\eHs_{n-1}(x,y,z).
\end{equation}
\end{theorem}

\begin{proof}
Differentiating (\ref{2.6}) partially with respect to $x$ multiplies its l.h.s.\ by $H(t)$, and
differentiating with respect to $z$ multiplies it by $H(t)^q$. Using (\ref{4.0}), applying the
Cauchy product rule and equating the coefficients of like powers of $t$, we arrive at (\ref{4.4a}) and
(\ref{4.4b}). Assertion (\ref{4.4c}) is (\ref{2.11}).
\end{proof}

In the Laguerre case, $H(t)=t/(t-1)$ gives $H_k=-k!$, and (\ref{4.4a}) yields
\begin{equation}\label{4.4d}
\frac{\partial}{\partial x}{}_{eH}L_n^{(\alpha)}(x,y,z)=-\sum_{k=0}^{n-1}{}_{eH}L_k^{(\alpha)}(x,y,z),
\end{equation}
which extends the classical formula $\frac{d}{dx}L_n^{(\alpha)}(x)=-\sum_{k=0}^{n-1}L_k^{(\alpha)}(x)$.

For the member of Example~3.1, $H(t)=\nu t$ gives $H_1=\nu$ and $H^{[q]}_q=q!\,\nu^q$, all other
coefficients being zero; also, the associated sequence is $\mathfrak s_n(w)=(\nu w)^n$. Hence
Theorems~\ref{T4.1} and~\ref{T4.4} give the following result.

\begin{corollary}\label{C4.H}
The polynomials $\eH_{n,m,\nu}(x,y,z)$ satisfy (\ref{3.6}), (\ref{3.7}) and
\begin{equation}\label{4.Hz}
\frac{\partial}{\partial z}\eH_{n,m,\nu}(x,y,z)=\nu^q\,n^{\underline{q}}\;\eH_{n-q,m,\nu}(x,y,z),
\end{equation}
where $n^{\underline q}=n!/(n-q)!$ for $q\le n$ and $n^{\underline q}=0$ otherwise.
\end{corollary}

All the relations above involve derivatives. For the Hermite member of Example~3.1 one can do
better and obtain a recurrence in $n$ alone, with polynomial coefficients. We use the
falling factorial $n^{\underline{k}}=n!/(n-k)!$ for $0\le k\le n$, and $n^{\underline k}=0$ for
$k>n$; polynomials with negative index are taken to be zero.

\begin{theorem}\label{T4.5}
The 2-variable truncated exponential based Gould--Hopper--generalized Hermite polynomials
$\mathcal H_n:=\eH_{n,m,\nu}(x,y,z)$ satisfy the recurrence relation
\begin{equation}\label{4.5a}
\begin{aligned}
\mathcal H_{n+1}={}&\nu x\,\mathcal H_n+q\nu^qz\,n^{\underline{q-1}}\mathcal H_{n-q+1}-m\,n^{\underline{m-1}}\mathcal H_{n-m+1}
+r\nu^ry\,n^{\underline{r-1}}\mathcal H_{n-r+1}+\nu^ry\,n^{\underline{r}}\mathcal H_{n-r+1}\\
&-\nu^{r+1}xy\,n^{\underline{r}}\mathcal H_{n-r}
-q\nu^{q+r}yz\,n^{\underline{q+r-1}}\mathcal H_{n-q-r+1}
+m\nu^ry\,n^{\underline{m+r-1}}\mathcal H_{n-m-r+1}.
\end{aligned}
\end{equation}
\end{theorem}

\begin{proof}
Let $G$ denote the l.h.s.\ of (\ref{3.1}). Differentiating $G$ with respect to $t$ and multiplying
by $1-y\nu^rt^r$, we find
\[
\big(1-y\nu^rt^r\big)\frac{\partial G}{\partial t}
=\Big[\big(\nu x+q\nu^qzt^{q-1}-mt^{m-1}\big)\big(1-y\nu^rt^r\big)+r\nu^ry\,t^{r-1}\Big]G .
\]
Since $t^j\sum_{n}\mathcal H_n\frac{t^n}{n!}=\sum_{n}n^{\underline j}\,\mathcal H_{n-j}\frac{t^n}{n!}$,
substituting (\ref{3.1}) in both sides, equating the coefficients of $t^n/n!$ and moving the
term $-\nu^ry\,n^{\underline r}\mathcal H_{n-r+1}$ to the r.h.s., we get (\ref{4.5a}).
\end{proof}

\begin{remark}
For $y=z=0$, (\ref{4.5a}) reduces to the known recurrence
$H_{n+1,m,\nu}(x)=\nu xH_{n,m,\nu}(x)-m\,n^{\underline{m-1}}H_{n-m+1,m,\nu}(x)$ of the generalized
Hermite polynomials; for $m=\nu=2$ this is the classical relation
$H_{n+1}(x)=2xH_n(x)-2nH_{n-1}(x)$. The same method gives recurrences for the other members, although the formulae quickly become
long.
\end{remark}

\section{Applications}

We now turn to two applications. The first is combinatorial: the exponential member of
Example~3.3 turns out to count a natural class of set partitions. The second is computational: we
look at the explicit form of some members and at where their zeros lie.

\subsection{Application to the enumeration of set partitions}

The exponential polynomials $\varphi_n(x)=\sum_{k=0}^{n}S(n,k)x^k$ are the generating polynomials of
set partitions: the Stirling number of the second kind $S(n,k)$ counts the partitions of an
$n$-element set into $k$ nonempty blocks, $\varphi_n(1)=B_n$ is the $n$th Bell number, and
$\sum_kk!\,S(n,k)=F_n$ is the $n$th ordered Bell (Fubini) number. We recall that
\cite{Jordan,Roman}
\begin{equation}\label{5.0}
\frac{(e^t-1)^N}{N!}=\sum_{n=N}^{\infty}S(n,N)\frac{t^n}{n!}.
\end{equation}
The member ${}_{eH}\varphi_n(x,y,z)$ of Example~3.3 extends this picture, as we now show.

\begin{theorem}\label{T5.1}
The polynomials ${}_{eH}\varphi_n(x,y,z)$ have the explicit representation
\begin{equation}\label{5.1}
{}_{eH}\varphi_n(x,y,z)=\sum_{\substack{a,j,k\ge0\\ a+qj+rk\le n}}
\frac{(a+qj+rk)!}{a!\,j!}\,S(n,a+qj+rk)\,x^a z^j y^k .
\end{equation}
\end{theorem}

\begin{proof}
Write $U=e^t-1$. Expanding the three factors of the l.h.s.\ of (\ref{3.20}), we have
\[
\exp(xU)\exp(zU^q)\frac{1}{1-yU^r}=\sum_{a=0}^{\infty}\frac{x^aU^a}{a!}\sum_{j=0}^{\infty}\frac{z^jU^{qj}}{j!}\sum_{k=0}^{\infty}y^kU^{rk}
=\sum_{a,j,k\ge0}\frac{x^az^jy^k}{a!\,j!}\,U^{a+qj+rk}.
\]
Using (\ref{5.0}) with $N=a+qj+rk$ and equating the coefficients of $t^n/n!$ in both sides, we obtain
(\ref{5.1}).
\end{proof}

\noindent\textbf{Combinatorial interpretation.} Formula (\ref{5.1}) has a simple meaning. Put
$[n]=\{1,\dots,n\}$ and $N=a+qj+rk$. There are $N!\,S(n,N)$ ordered partitions of $[n]$ into $N$
blocks. Take one, and split its list of blocks into three parts. The first $a$ blocks we regard as a
set; call them \emph{free} blocks. The next $qj$ blocks we cut into $j$ consecutive ordered
$q$-tuples, which we call \emph{$q$-clusters}, and we forget the order in which the clusters come.
The last $rk$ blocks we cut into $k$ ordered $r$-tuples, the \emph{$r$-chains}, and this time we keep
their order. Each structure obtained in this way comes from exactly $a!\,j!$ ordered partitions, so
the coefficient of $x^az^jy^k$ in (\ref{5.1}) counts the partitions of $[n]$ into $a$ free blocks,
$j$ clusters and a sequence of $k$ chains. In other words, $x$ marks free blocks, $z$ marks clusters
and $y$ marks chains. It is pleasant that the two ingredients of the construction show up so clearly
here: the Gould--Hopper factor $\exp(zU^q)$ is responsible for the clusters, and the truncated
exponential factor $1/(1-yU^r)$ for the sequence of chains.

\begin{theorem}\label{T5.2}
The polynomials ${}_{eH}\varphi_n(x,y,z)$ satisfy the recurrence relation
\begin{equation}\label{5.2}
{}_{eH}\varphi_n(x,y,z)={}_{H^{(q)}}\varphi_n(x,z)+y\sum_{k=r}^{n}\binom nk\,r!\,S(k,r)\;{}_{eH}\varphi_{n-k}(x,y,z),
\end{equation}
where ${}_{H^{(q)}}\varphi_n(x,z)={}_{eH}\varphi_n(x,0,z)$ are the Gould--Hopper--exponential polynomials,
with generating function $\exp\big(x(e^t-1)+z(e^t-1)^q\big)$.
\end{theorem}

\begin{proof}
Let $G$ be the l.h.s.\ of (\ref{3.20}) and $G_0=\exp(xU+zU^q)$. Then $(1-yU^r)G=G_0$, that is,
$G=G_0+yU^rG$. By (\ref{5.0}), $U^r=\sum_{k\ge r}r!\,S(k,r)\frac{t^k}{k!}$. Using the Cauchy product rule and
equating the coefficients of $t^n/n!$, we arrive at (\ref{5.2}).
\end{proof}

Read combinatorially, (\ref{5.2}) says that either there are no chains, or we can remove the first
chain, which uses some $k$ of the $n$ elements and can be formed in $r!\,S(k,r)$ ways; it is the
combinatorial counterpart of (\ref{4.3a}). Specializing the variables gives several familiar, and
some less familiar, sequences.

\begin{corollary}\label{C5.3}
\begin{enumerate}
\item[(i)] ${}_{eH}\varphi_n(x,0,0)=\varphi_n(x)$, and ${}_{eH}\varphi_n(1,0,0)=B_n$.
\item[(ii)] For $r=1$, ${}_{eH}\varphi_n(0,1,0)=\sum_{k}k!\,S(n,k)=F_n$, the ordered Bell numbers, with
generating function $1/(2-e^t)$; in this case (\ref{5.2}) reduces to the classical recurrence
$F_n=\sum_{k=1}^{n}\binom nkF_{n-k}$, $n\ge1$.
\item[(iii)] For general $r$, $a_n^{(r)}:={}_{eH}\varphi_n(0,1,0)=\sum_{k}(rk)!\,S(n,rk)$ counts the
ordered partitions of $[n]$ whose number of blocks is a multiple of $r$. For $r=2$, since
$r!\,S(k,2)=2^k-2$ and $1/(1-(e^t-1)^2)=e^{-t}/(2-e^t)$, we have
\begin{equation}\label{5.3}
a_n^{(2)}=\delta_{n,0}+\sum_{k=2}^{n}\binom nk\big(2^k-2\big)a_{n-k}^{(2)}
=\sum_{k=0}^{n}\binom nk(-1)^{n-k}F_k .
\end{equation}
\item[(iv)] $b_n^{(q)}:={}_{eH}\varphi_n(0,0,1)=\sum_{j}\frac{(qj)!}{j!}S(n,qj)$ counts the partitions of $[n]$ into
a set of $q$-clusters.
\end{enumerate}
\end{corollary}

Table~\ref{tabNum} lists the first values. We computed them from (\ref{5.1}) and checked them
against (\ref{5.2}) and (\ref{5.3}).

\begin{table}[ht]
\centering\small
\caption{Values of ${}_{eH}\varphi_n(x,y,z)$ at special points, $n=0,1,\dots,9$.}\label{tabNum}
\renewcommand{\arraystretch}{1.35}
\setlength{\tabcolsep}{3.2pt}
\begin{tabular}{@{}l rrrrrrrrrr@{}}
\hline
& $n=0$ & 1 & 2 & 3 & 4 & 5 & 6 & 7 & 8 & 9\\
\hline
$B_n={}_{eH}\varphi_n(1,0,0)$ & 1 & 1 & 2 & 5 & 15 & 52 & 203 & 877 & 4140 & 21147\\
$F_n={}_{eH}\varphi_n(0,1,0)$, $r=1$ & 1 & 1 & 3 & 13 & 75 & 541 & 4683 & 47293 & 545835 & 7087261\\
$a_n={}_{eH}\varphi_n(0,1,0)$, $r=2$ & 1 & 0 & 2 & 6 & 38 & 270 & 2342 & 23646 & 272918 & 3543630\\
$b_n={}_{eH}\varphi_n(0,0,1)$, $q=3$ & 1 & 0 & 0 & 6 & 36 & 150 & 900 & 9366 & 101556 & 1031190\\
$c_n={}_{eH}\varphi_n(1,1,1)$, $r=2,q=3$ & 1 & 1 & 4 & 23 & 161 & 1302 & 12355 & 135137 & 1662274 & 22643193\\
\hline
\end{tabular}
\end{table}

To see the definitions at work in the smallest cases: $a_2^{(2)}=2$ because $[2]$ has exactly two
ordered partitions into two blocks, $(\{1\},\{2\})$ and $(\{2\},\{1\})$; and $b_3^{(3)}=6$ because the
only way to form a $3$-cluster from $[3]$ is to order its three singletons, which can be done in $3!$
ways. The sequence $c_n$ counts all three kinds of structure at once. We have not checked whether
$a_n^{(2)}$, $b_n^{(3)}$ and $c_n$ have appeared elsewhere in the literature.

\subsection{Explicit forms and distribution of zeros}

Formulae (\ref{3.5}) and (\ref{3.12}) make it easy to compute members of the family exactly, in
rational arithmetic. Tables~\ref{tabHn} and~\ref{tabLn} list the first few polynomials for
$r=2$ and $q=3$: the member of Example~3.1 with $m=\nu=2$, which is based on the classical Hermite
polynomials $H_n(x)$, and the member of Example~3.2 with $\alpha=0$. For $y=z=0$ they reduce to
$H_n(x)$ and $L_n(x)$, respectively. The terms containing $y$ and $z$ are the corrections coming from the truncated exponential and
Gould--Hopper parts; they are exactly the derivative terms in (\ref{2.18}).

\begin{table}[ht]
\centering\small
\caption{The polynomials ${}_{eH}H_{n,2,2}(x,y,z)$ for $r=2$, $q=3$.}\label{tabHn}
\renewcommand{\arraystretch}{1.4}
\begin{tabular}{@{}c l@{}}
\hline
$n$ & ${}_{eH}H_{n,2,2}(x,y,z)$\\
\hline
0 & $1$\\
1 & $2x$\\
2 & $4x^{2} + 8y - 2$\\
3 & $8x^{3} + 48xy + 48z - 12x$\\
4 & $16x^{4} + 192x^{2}y + 384xz + 384y^{2} - 48x^{2} - 96y + 12$\\
5 & $32x^{5} + 640x^{3}y + 1920x^{2}z + 3840xy^{2} + 3840yz - 160x^{3} - 960xy - 960z + 120x$\\
\hline
\end{tabular}
\end{table}

\begin{table}[ht]
\centering\small
\caption{The polynomials ${}_{eH}L_n(x,y,z)$ ($\alpha=0$) for $r=2$, $q=3$.}\label{tabLn}
\renewcommand{\arraystretch}{1.4}
\begin{tabular}{@{}c l@{}}
\hline
$n$ & ${}_{eH}L_n(x,y,z)$\\
\hline
0 & $1$\\
1 & $- x + 1$\\
2 & $\tfrac{1}{2}x^{2} + y - 2x + 1$\\
3 & $- \tfrac{1}{6}x^{3} - xy - z + \tfrac{3}{2}x^{2} + 3y - 3x + 1$\\
4 & $\tfrac{1}{24}x^{4} + \tfrac{1}{2}x^{2}y + xz + y^{2} - \tfrac{2}{3}x^{3} - 4xy - 4z + 3x^{2} + 6y - 4x + 1$\\
\hline
\end{tabular}
\end{table}

\begin{figure}[ht]
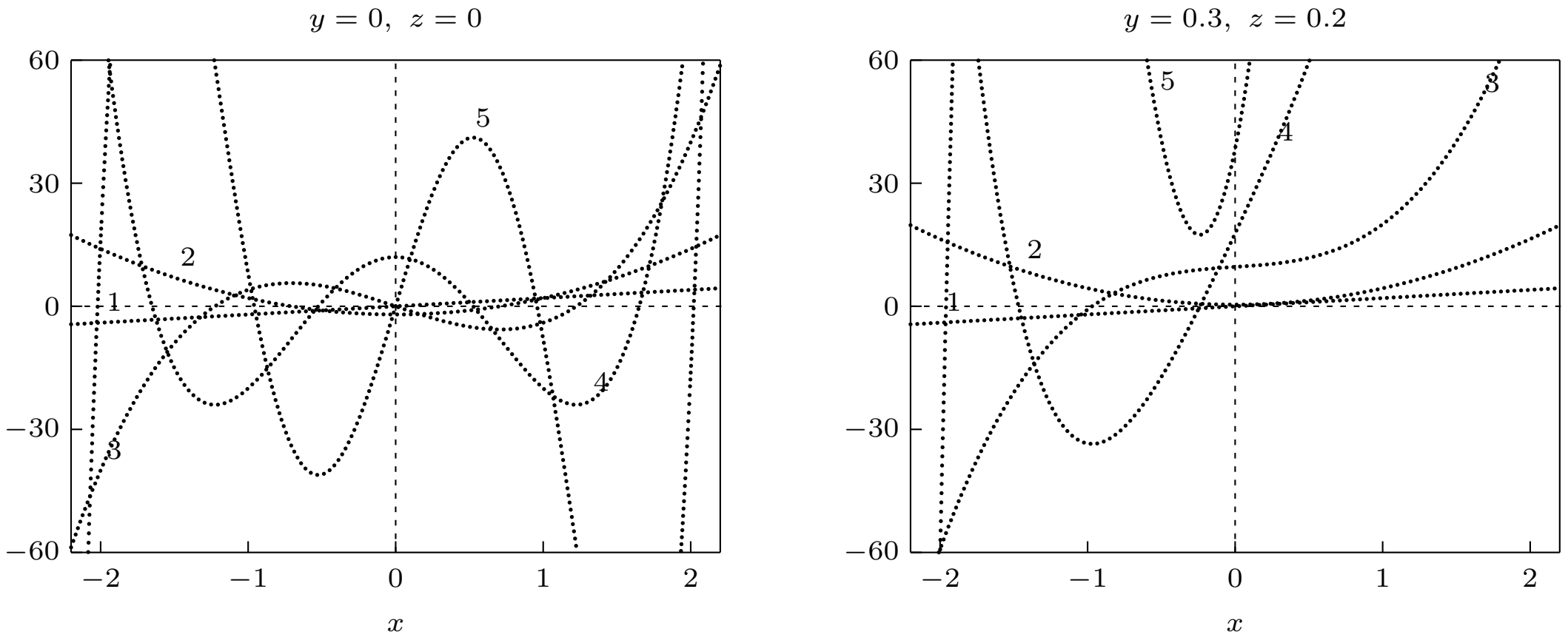

\centering
\setlength{\unitlength}{1mm}
%
\caption{Graphs of ${}_{eH}H_{n,2,2}(x,y,z)$, $n=1,\dots,5$, with $r=2$, $q=3$; each curve is labelled by $n$.}\label{fig1}
\end{figure}

Figure~\ref{fig1} shows the graphs of ${}_{eH}H_{n,2,2}(x,y,z)$, $n=1,\dots,5$, for $y=z=0$ and for
$y=0.3$, $z=0.2$. Even these small values of $y$ and $z$ change the picture noticeably: the polynomials oscillate
much less on the real line.

\noindent\textbf{Number of real zeros.} The classical Hermite and Laguerre polynomials are orthogonal,
so their zeros are real and simple. The new members are not orthogonal in general, and we wanted to
see how many real zeros survive. Table~\ref{tabReal} gives the exact number of distinct real zeros of
${}_{eH}H_{n,2,2}(x,y,z)$ and ${}_{eH}L_n(x,y,z)$ for $n=5,10,15,20$ and several rational values of $y$ and
$z$. We used Sturm sequences in exact rational arithmetic, so these counts involve no rounding.

\begin{table}[ht]
\centering\small
\caption{Exact number of distinct real zeros, $r=2$, $q=3$.}\label{tabReal}
\renewcommand{\arraystretch}{1.25}
\setlength{\tabcolsep}{4pt}
\begin{tabular}{@{}cc ccccc ccccc@{}}
\hline
& & \multicolumn{5}{c}{${}_{eH}H_{n,2,2}(x,y,z)$, $y=$} & \multicolumn{5}{c}{${}_{eH}L_n(x,y,z)$, $y=$}\\
\cline{3-7}\cline{8-12}
$n$ & $z$ & $-0.3$ & $-0.1$ & $0$ & $0.1$ & $0.3$ & $-0.3$ & $-0.1$ & $0$ & $0.1$ & $0.3$\\
\hline
5 & 0 & 5 & 5 & 5 & 5 & 1 & 5 & 5 & 5 & 5 & 3\\
 & 0.1 & 3 & 3 & 3 & 3 & 1 & 5 & 5 & 5 & 5 & 5\\
 & 0.3 & 3 & 3 & 3 & 3 & 1 & 5 & 5 & 5 & 5 & 5\\
\hline
10 & 0 & 6 & 10 & 10 & 2 & 0 & 10 & 10 & 10 & 8 & 8\\
 & 0.1 & 6 & 6 & 6 & 4 & 0 & 10 & 10 & 10 & 10 & 8\\
 & 0.3 & 6 & 4 & 4 & 4 & 4 & 10 & 10 & 10 & 10 & 10\\
\hline
15 & 0 & 7 & 11 & 15 & 1 & 1 & 13 & 15 & 15 & 13 & 11\\
 & 0.1 & 7 & 9 & 7 & 7 & 1 & 15 & 15 & 15 & 15 & 11\\
 & 0.3 & 7 & 7 & 7 & 5 & 1 & 15 & 15 & 15 & 15 & 15\\
\hline
20 & 0 & 8 & 12 & 20 & 0 & 0 & 18 & 18 & 20 & 16 & 14\\
 & 0.1 & 8 & 12 & 10 & 6 & 0 & 20 & 20 & 20 & 20 & 14\\
 & 0.3 & 10 & 8 & 8 & 8 & 0 & 20 & 20 & 20 & 20 & 18\\
\hline
\end{tabular}
\end{table}

A few things stand out. For $y=z=0$ all zeros are real, as they must be. For the Hermite member, a
positive $y$ removes the real zeros very quickly: with $y=0.3$ and $z=0$, the polynomials of degree
$10$ and $20$ have none at all. A small negative $y$ is much less destructive; with $y=-0.1$, $z=0$,
all ten zeros of the degree-$10$ polynomial are still real. The Laguerre member behaves quite
differently. Its zeros are far more stable: for $z=0.3$ every zero is real for all values of $y$ in
the table up to $n=15$, and in no case in the table do fewer than three fifths of the zeros lie on
the real line.

\noindent\textbf{Distribution of zeros in the complex plane.} Figures~\ref{fig2} and~\ref{fig3} show
the zeros of ${}_{eH}H_{20,2,2}(x,y,z)$ and ${}_{eH}L_{20}(x,y,z)$ in the complex $x$-plane for four
choices of $(y,z)$. The zeros were computed numerically from the exact coefficients; the relative
residual of every computed zero is below $10^{-13}$, and the number of real zeros agrees with
Table~\ref{tabReal}.

\begin{figure}[ht]
\centering
\setlength{\unitlength}{1mm}
\begin{picture}(155,50)
\put(10,12){\line(1,0){28}}
\put(10,42){\line(1,0){28}}
\put(10,12){\line(0,1){30}}
\put(38,12){\line(0,1){30}}
\put(10,27){\line(1,0){0.5}}
\put(11.2,27){\line(1,0){0.5}}
\put(12.4,27){\line(1,0){0.5}}
\put(13.6,27){\line(1,0){0.5}}
\put(14.8,27){\line(1,0){0.5}}
\put(16,27){\line(1,0){0.5}}
\put(17.2,27){\line(1,0){0.5}}
\put(18.4,27){\line(1,0){0.5}}
\put(19.6,27){\line(1,0){0.5}}
\put(20.8,27){\line(1,0){0.5}}
\put(22,27){\line(1,0){0.5}}
\put(23.2,27){\line(1,0){0.5}}
\put(24.4,27){\line(1,0){0.5}}
\put(25.6,27){\line(1,0){0.5}}
\put(26.8,27){\line(1,0){0.5}}
\put(28,27){\line(1,0){0.5}}
\put(29.2,27){\line(1,0){0.5}}
\put(30.4,27){\line(1,0){0.5}}
\put(31.6,27){\line(1,0){0.5}}
\put(32.8,27){\line(1,0){0.5}}
\put(34,27){\line(1,0){0.5}}
\put(35.2,27){\line(1,0){0.5}}
\put(36.4,27){\line(1,0){0.5}}
\put(37.6,27){\line(1,0){0.5}}
\put(24,12){\line(0,1){0.5}}
\put(24,13.2){\line(0,1){0.5}}
\put(24,14.4){\line(0,1){0.5}}
\put(24,15.6){\line(0,1){0.5}}
\put(24,16.8){\line(0,1){0.5}}
\put(24,18){\line(0,1){0.5}}
\put(24,19.2){\line(0,1){0.5}}
\put(24,20.4){\line(0,1){0.5}}
\put(24,21.6){\line(0,1){0.5}}
\put(24,22.8){\line(0,1){0.5}}
\put(24,24){\line(0,1){0.5}}
\put(24,25.2){\line(0,1){0.5}}
\put(24,26.4){\line(0,1){0.5}}
\put(24,27.6){\line(0,1){0.5}}
\put(24,28.8){\line(0,1){0.5}}
\put(24,30){\line(0,1){0.5}}
\put(24,31.2){\line(0,1){0.5}}
\put(24,32.4){\line(0,1){0.5}}
\put(24,33.6){\line(0,1){0.5}}
\put(24,34.8){\line(0,1){0.5}}
\put(24,36){\line(0,1){0.5}}
\put(24,37.2){\line(0,1){0.5}}
\put(24,38.4){\line(0,1){0.5}}
\put(24,39.6){\line(0,1){0.5}}
\put(24,40.8){\line(0,1){0.5}}
\put(14,12){\line(0,1){1}}
\put(14,10.5){\makebox(0,0)[t]{\scriptsize $-5$}}
\put(24,12){\line(0,1){1}}
\put(24,10.5){\makebox(0,0)[t]{\scriptsize $0$}}
\put(34,12){\line(0,1){1}}
\put(34,10.5){\makebox(0,0)[t]{\scriptsize $5$}}
\put(10,19.5){\line(1,0){1}}
\put(9,19.5){\makebox(0,0)[r]{\scriptsize $-5$}}
\put(10,27){\line(1,0){1}}
\put(9,27){\makebox(0,0)[r]{\scriptsize $0$}}
\put(10,34.5){\line(1,0){1}}
\put(9,34.5){\makebox(0,0)[r]{\scriptsize $5$}}
\put(24,44.5){\makebox(0,0)[b]{\scriptsize $y=0,\ z=0$}}
\put(24,6){\makebox(0,0)[t]{\scriptsize Re $x$}}
\put(1,27){\makebox(0,0)[r]{\scriptsize Im $x$}}
\put(13.23,27){\circle*{1}}
\put(14.79,27){\circle*{1}}
\put(16.11,27){\circle*{1}}
\put(17.3,27){\circle*{1}}
\put(18.42,27){\circle*{1}}
\put(19.49,27){\circle*{1}}
\put(20.52,27){\circle*{1}}
\put(21.53,27){\circle*{1}}
\put(22.53,27){\circle*{1}}
\put(23.51,27){\circle*{1}}
\put(24.49,27){\circle*{1}}
\put(25.47,27){\circle*{1}}
\put(26.47,27){\circle*{1}}
\put(27.48,27){\circle*{1}}
\put(28.51,27){\circle*{1}}
\put(29.58,27){\circle*{1}}
\put(30.7,27){\circle*{1}}
\put(31.89,27){\circle*{1}}
\put(33.21,27){\circle*{1}}
\put(34.77,27){\circle*{1}}
\put(47,12){\line(1,0){28}}
\put(47,42){\line(1,0){28}}
\put(47,12){\line(0,1){30}}
\put(75,12){\line(0,1){30}}
\put(47,27){\line(1,0){0.5}}
\put(48.2,27){\line(1,0){0.5}}
\put(49.4,27){\line(1,0){0.5}}
\put(50.6,27){\line(1,0){0.5}}
\put(51.8,27){\line(1,0){0.5}}
\put(53,27){\line(1,0){0.5}}
\put(54.2,27){\line(1,0){0.5}}
\put(55.4,27){\line(1,0){0.5}}
\put(56.6,27){\line(1,0){0.5}}
\put(57.8,27){\line(1,0){0.5}}
\put(59,27){\line(1,0){0.5}}
\put(60.2,27){\line(1,0){0.5}}
\put(61.4,27){\line(1,0){0.5}}
\put(62.6,27){\line(1,0){0.5}}
\put(63.8,27){\line(1,0){0.5}}
\put(65,27){\line(1,0){0.5}}
\put(66.2,27){\line(1,0){0.5}}
\put(67.4,27){\line(1,0){0.5}}
\put(68.6,27){\line(1,0){0.5}}
\put(69.8,27){\line(1,0){0.5}}
\put(71,27){\line(1,0){0.5}}
\put(72.2,27){\line(1,0){0.5}}
\put(73.4,27){\line(1,0){0.5}}
\put(74.6,27){\line(1,0){0.5}}
\put(61,12){\line(0,1){0.5}}
\put(61,13.2){\line(0,1){0.5}}
\put(61,14.4){\line(0,1){0.5}}
\put(61,15.6){\line(0,1){0.5}}
\put(61,16.8){\line(0,1){0.5}}
\put(61,18){\line(0,1){0.5}}
\put(61,19.2){\line(0,1){0.5}}
\put(61,20.4){\line(0,1){0.5}}
\put(61,21.6){\line(0,1){0.5}}
\put(61,22.8){\line(0,1){0.5}}
\put(61,24){\line(0,1){0.5}}
\put(61,25.2){\line(0,1){0.5}}
\put(61,26.4){\line(0,1){0.5}}
\put(61,27.6){\line(0,1){0.5}}
\put(61,28.8){\line(0,1){0.5}}
\put(61,30){\line(0,1){0.5}}
\put(61,31.2){\line(0,1){0.5}}
\put(61,32.4){\line(0,1){0.5}}
\put(61,33.6){\line(0,1){0.5}}
\put(61,34.8){\line(0,1){0.5}}
\put(61,36){\line(0,1){0.5}}
\put(61,37.2){\line(0,1){0.5}}
\put(61,38.4){\line(0,1){0.5}}
\put(61,39.6){\line(0,1){0.5}}
\put(61,40.8){\line(0,1){0.5}}
\put(53.22,12){\line(0,1){1}}
\put(53.22,10.5){\makebox(0,0)[t]{\scriptsize $-5$}}
\put(61,12){\line(0,1){1}}
\put(61,10.5){\makebox(0,0)[t]{\scriptsize $0$}}
\put(68.78,12){\line(0,1){1}}
\put(68.78,10.5){\makebox(0,0)[t]{\scriptsize $5$}}
\put(47,19.5){\line(1,0){1}}
\put(46,19.5){\makebox(0,0)[r]{\scriptsize $-5$}}
\put(47,27){\line(1,0){1}}
\put(46,27){\makebox(0,0)[r]{\scriptsize $0$}}
\put(47,34.5){\line(1,0){1}}
\put(46,34.5){\makebox(0,0)[r]{\scriptsize $5$}}
\put(61,44.5){\makebox(0,0)[b]{\scriptsize $y=0.3,\ z=0$}}
\put(61,6){\makebox(0,0)[t]{\scriptsize Re $x$}}
\put(49.95,19.96){\circle*{1}}
\put(49.95,34.04){\circle*{1}}
\put(54.41,19.86){\circle*{1}}
\put(54.41,34.14){\circle*{1}}
\put(57.56,20.37){\circle*{1}}
\put(57.56,33.63){\circle*{1}}
\put(60.01,21.14){\circle*{1}}
\put(60.01,32.86){\circle*{1}}
\put(61,25.71){\circle*{1}}
\put(61,28.29){\circle*{1}}
\put(61,23.13){\circle*{1}}
\put(61,30.87){\circle*{1}}
\put(61.99,21.14){\circle*{1}}
\put(61.99,32.86){\circle*{1}}
\put(64.44,20.37){\circle*{1}}
\put(64.44,33.63){\circle*{1}}
\put(67.59,19.86){\circle*{1}}
\put(67.59,34.14){\circle*{1}}
\put(72.05,19.96){\circle*{1}}
\put(72.05,34.04){\circle*{1}}
\put(84,12){\line(1,0){28}}
\put(84,42){\line(1,0){28}}
\put(84,12){\line(0,1){30}}
\put(112,12){\line(0,1){30}}
\put(84,27){\line(1,0){0.5}}
\put(85.2,27){\line(1,0){0.5}}
\put(86.4,27){\line(1,0){0.5}}
\put(87.6,27){\line(1,0){0.5}}
\put(88.8,27){\line(1,0){0.5}}
\put(90,27){\line(1,0){0.5}}
\put(91.2,27){\line(1,0){0.5}}
\put(92.4,27){\line(1,0){0.5}}
\put(93.6,27){\line(1,0){0.5}}
\put(94.8,27){\line(1,0){0.5}}
\put(96,27){\line(1,0){0.5}}
\put(97.2,27){\line(1,0){0.5}}
\put(98.4,27){\line(1,0){0.5}}
\put(99.6,27){\line(1,0){0.5}}
\put(100.8,27){\line(1,0){0.5}}
\put(102,27){\line(1,0){0.5}}
\put(103.2,27){\line(1,0){0.5}}
\put(104.4,27){\line(1,0){0.5}}
\put(105.6,27){\line(1,0){0.5}}
\put(106.8,27){\line(1,0){0.5}}
\put(108,27){\line(1,0){0.5}}
\put(109.2,27){\line(1,0){0.5}}
\put(110.4,27){\line(1,0){0.5}}
\put(111.6,27){\line(1,0){0.5}}
\put(102.2,12){\line(0,1){0.5}}
\put(102.2,13.2){\line(0,1){0.5}}
\put(102.2,14.4){\line(0,1){0.5}}
\put(102.2,15.6){\line(0,1){0.5}}
\put(102.2,16.8){\line(0,1){0.5}}
\put(102.2,18){\line(0,1){0.5}}
\put(102.2,19.2){\line(0,1){0.5}}
\put(102.2,20.4){\line(0,1){0.5}}
\put(102.2,21.6){\line(0,1){0.5}}
\put(102.2,22.8){\line(0,1){0.5}}
\put(102.2,24){\line(0,1){0.5}}
\put(102.2,25.2){\line(0,1){0.5}}
\put(102.2,26.4){\line(0,1){0.5}}
\put(102.2,27.6){\line(0,1){0.5}}
\put(102.2,28.8){\line(0,1){0.5}}
\put(102.2,30){\line(0,1){0.5}}
\put(102.2,31.2){\line(0,1){0.5}}
\put(102.2,32.4){\line(0,1){0.5}}
\put(102.2,33.6){\line(0,1){0.5}}
\put(102.2,34.8){\line(0,1){0.5}}
\put(102.2,36){\line(0,1){0.5}}
\put(102.2,37.2){\line(0,1){0.5}}
\put(102.2,38.4){\line(0,1){0.5}}
\put(102.2,39.6){\line(0,1){0.5}}
\put(102.2,40.8){\line(0,1){0.5}}
\put(88.2,12){\line(0,1){1}}
\put(88.2,10.5){\makebox(0,0)[t]{\scriptsize $-10$}}
\put(102.2,12){\line(0,1){1}}
\put(102.2,10.5){\makebox(0,0)[t]{\scriptsize $0$}}
\put(84,19.5){\line(1,0){1}}
\put(83,19.5){\makebox(0,0)[r]{\scriptsize $-5$}}
\put(84,27){\line(1,0){1}}
\put(83,27){\makebox(0,0)[r]{\scriptsize $0$}}
\put(84,34.5){\line(1,0){1}}
\put(83,34.5){\makebox(0,0)[r]{\scriptsize $5$}}
\put(98,44.5){\makebox(0,0)[b]{\scriptsize $y=0,\ z=0.3$}}
\put(98,6){\makebox(0,0)[t]{\scriptsize Re $x$}}
\put(86.08,27){\circle*{1}}
\put(89.53,27){\circle*{1}}
\put(92.32,27){\circle*{1}}
\put(94.77,27){\circle*{1}}
\put(96.99,27){\circle*{1}}
\put(99.04,27){\circle*{1}}
\put(100.96,27){\circle*{1}}
\put(102.71,27){\circle*{1}}
\put(103.86,25.98){\circle*{1}}
\put(103.86,28.02){\circle*{1}}
\put(104.87,24.2){\circle*{1}}
\put(104.87,29.8){\circle*{1}}
\put(105.97,22.27){\circle*{1}}
\put(105.97,31.73){\circle*{1}}
\put(107.2,20.14){\circle*{1}}
\put(107.2,33.86){\circle*{1}}
\put(108.59,17.7){\circle*{1}}
\put(108.59,36.3){\circle*{1}}
\put(110.31,14.68){\circle*{1}}
\put(110.31,39.32){\circle*{1}}
\put(121,12){\line(1,0){28}}
\put(121,42){\line(1,0){28}}
\put(121,12){\line(0,1){30}}
\put(149,12){\line(0,1){30}}
\put(121,27){\line(1,0){0.5}}
\put(122.2,27){\line(1,0){0.5}}
\put(123.4,27){\line(1,0){0.5}}
\put(124.6,27){\line(1,0){0.5}}
\put(125.8,27){\line(1,0){0.5}}
\put(127,27){\line(1,0){0.5}}
\put(128.2,27){\line(1,0){0.5}}
\put(129.4,27){\line(1,0){0.5}}
\put(130.6,27){\line(1,0){0.5}}
\put(131.8,27){\line(1,0){0.5}}
\put(133,27){\line(1,0){0.5}}
\put(134.2,27){\line(1,0){0.5}}
\put(135.4,27){\line(1,0){0.5}}
\put(136.6,27){\line(1,0){0.5}}
\put(137.8,27){\line(1,0){0.5}}
\put(139,27){\line(1,0){0.5}}
\put(140.2,27){\line(1,0){0.5}}
\put(141.4,27){\line(1,0){0.5}}
\put(142.6,27){\line(1,0){0.5}}
\put(143.8,27){\line(1,0){0.5}}
\put(145,27){\line(1,0){0.5}}
\put(146.2,27){\line(1,0){0.5}}
\put(147.4,27){\line(1,0){0.5}}
\put(148.6,27){\line(1,0){0.5}}
\put(138.11,12){\line(0,1){0.5}}
\put(138.11,13.2){\line(0,1){0.5}}
\put(138.11,14.4){\line(0,1){0.5}}
\put(138.11,15.6){\line(0,1){0.5}}
\put(138.11,16.8){\line(0,1){0.5}}
\put(138.11,18){\line(0,1){0.5}}
\put(138.11,19.2){\line(0,1){0.5}}
\put(138.11,20.4){\line(0,1){0.5}}
\put(138.11,21.6){\line(0,1){0.5}}
\put(138.11,22.8){\line(0,1){0.5}}
\put(138.11,24){\line(0,1){0.5}}
\put(138.11,25.2){\line(0,1){0.5}}
\put(138.11,26.4){\line(0,1){0.5}}
\put(138.11,27.6){\line(0,1){0.5}}
\put(138.11,28.8){\line(0,1){0.5}}
\put(138.11,30){\line(0,1){0.5}}
\put(138.11,31.2){\line(0,1){0.5}}
\put(138.11,32.4){\line(0,1){0.5}}
\put(138.11,33.6){\line(0,1){0.5}}
\put(138.11,34.8){\line(0,1){0.5}}
\put(138.11,36){\line(0,1){0.5}}
\put(138.11,37.2){\line(0,1){0.5}}
\put(138.11,38.4){\line(0,1){0.5}}
\put(138.11,39.6){\line(0,1){0.5}}
\put(138.11,40.8){\line(0,1){0.5}}
\put(130.33,12){\line(0,1){1}}
\put(130.33,10.5){\makebox(0,0)[t]{\scriptsize $-5$}}
\put(138.11,12){\line(0,1){1}}
\put(138.11,10.5){\makebox(0,0)[t]{\scriptsize $0$}}
\put(145.89,12){\line(0,1){1}}
\put(145.89,10.5){\makebox(0,0)[t]{\scriptsize $5$}}
\put(121,19.5){\line(1,0){1}}
\put(120,19.5){\makebox(0,0)[r]{\scriptsize $-5$}}
\put(121,27){\line(1,0){1}}
\put(120,27){\makebox(0,0)[r]{\scriptsize $0$}}
\put(121,34.5){\line(1,0){1}}
\put(120,34.5){\makebox(0,0)[r]{\scriptsize $5$}}
\put(135,44.5){\makebox(0,0)[b]{\scriptsize $y=0.3,\ z=0.3$}}
\put(135,6){\makebox(0,0)[t]{\scriptsize Re $x$}}
\put(123.78,23.29){\circle*{1}}
\put(123.78,30.71){\circle*{1}}
\put(129.76,24.24){\circle*{1}}
\put(129.76,29.76){\circle*{1}}
\put(134.43,25.18){\circle*{1}}
\put(134.43,28.82){\circle*{1}}
\put(136.8,25.81){\circle*{1}}
\put(136.8,28.19){\circle*{1}}
\put(138.08,23.78){\circle*{1}}
\put(138.08,30.22){\circle*{1}}
\put(139.8,21.83){\circle*{1}}
\put(139.8,32.17){\circle*{1}}
\put(141.7,19.87){\circle*{1}}
\put(141.7,34.13){\circle*{1}}
\put(143.77,18){\circle*{1}}
\put(143.77,36){\circle*{1}}
\put(145.65,16.27){\circle*{1}}
\put(145.65,37.73){\circle*{1}}
\put(147.34,13.62){\circle*{1}}
\put(147.34,40.38){\circle*{1}}
\end{picture}
\caption{Zeros of ${}_{eH}H_{20,2,2}(x,y,z)$ in the complex $x$-plane, $r=2$, $q=3$.}\label{fig2}
\end{figure}
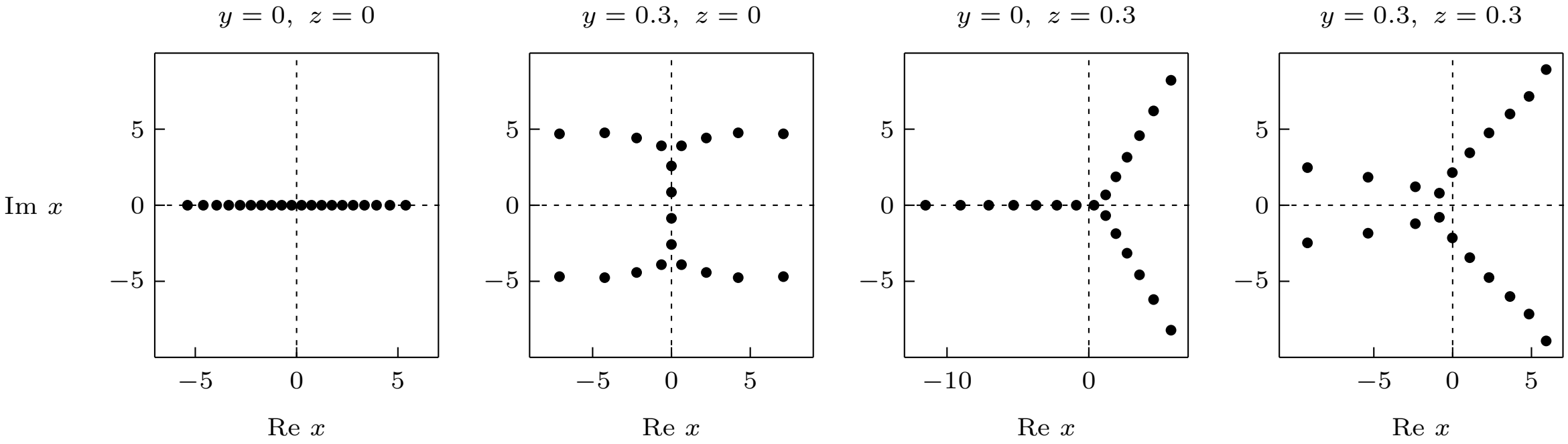

\begin{figure}[ht]
\centering
\setlength{\unitlength}{1mm}
\begin{picture}(155,50)
\put(10,12){\line(1,0){28}}
\put(10,42){\line(1,0){28}}
\put(10,12){\line(0,1){30}}
\put(38,12){\line(0,1){30}}
\put(10,27){\line(1,0){0.5}}
\put(11.2,27){\line(1,0){0.5}}
\put(12.4,27){\line(1,0){0.5}}
\put(13.6,27){\line(1,0){0.5}}
\put(14.8,27){\line(1,0){0.5}}
\put(16,27){\line(1,0){0.5}}
\put(17.2,27){\line(1,0){0.5}}
\put(18.4,27){\line(1,0){0.5}}
\put(19.6,27){\line(1,0){0.5}}
\put(20.8,27){\line(1,0){0.5}}
\put(22,27){\line(1,0){0.5}}
\put(23.2,27){\line(1,0){0.5}}
\put(24.4,27){\line(1,0){0.5}}
\put(25.6,27){\line(1,0){0.5}}
\put(26.8,27){\line(1,0){0.5}}
\put(28,27){\line(1,0){0.5}}
\put(29.2,27){\line(1,0){0.5}}
\put(30.4,27){\line(1,0){0.5}}
\put(31.6,27){\line(1,0){0.5}}
\put(32.8,27){\line(1,0){0.5}}
\put(34,27){\line(1,0){0.5}}
\put(35.2,27){\line(1,0){0.5}}
\put(36.4,27){\line(1,0){0.5}}
\put(37.6,27){\line(1,0){0.5}}
\put(10.41,12){\line(0,1){0.5}}
\put(10.41,13.2){\line(0,1){0.5}}
\put(10.41,14.4){\line(0,1){0.5}}
\put(10.41,15.6){\line(0,1){0.5}}
\put(10.41,16.8){\line(0,1){0.5}}
\put(10.41,18){\line(0,1){0.5}}
\put(10.41,19.2){\line(0,1){0.5}}
\put(10.41,20.4){\line(0,1){0.5}}
\put(10.41,21.6){\line(0,1){0.5}}
\put(10.41,22.8){\line(0,1){0.5}}
\put(10.41,24){\line(0,1){0.5}}
\put(10.41,25.2){\line(0,1){0.5}}
\put(10.41,26.4){\line(0,1){0.5}}
\put(10.41,27.6){\line(0,1){0.5}}
\put(10.41,28.8){\line(0,1){0.5}}
\put(10.41,30){\line(0,1){0.5}}
\put(10.41,31.2){\line(0,1){0.5}}
\put(10.41,32.4){\line(0,1){0.5}}
\put(10.41,33.6){\line(0,1){0.5}}
\put(10.41,34.8){\line(0,1){0.5}}
\put(10.41,36){\line(0,1){0.5}}
\put(10.41,37.2){\line(0,1){0.5}}
\put(10.41,38.4){\line(0,1){0.5}}
\put(10.41,39.6){\line(0,1){0.5}}
\put(10.41,40.8){\line(0,1){0.5}}
\put(10.41,12){\line(0,1){1}}
\put(10.41,10.5){\makebox(0,0)[t]{\scriptsize $0$}}
\put(20.55,12){\line(0,1){1}}
\put(20.55,10.5){\makebox(0,0)[t]{\scriptsize $25$}}
\put(30.7,12){\line(0,1){1}}
\put(30.7,10.5){\makebox(0,0)[t]{\scriptsize $50$}}
\put(10,19.5){\line(1,0){1}}
\put(9,19.5){\makebox(0,0)[r]{\scriptsize $-2$}}
\put(10,27){\line(1,0){1}}
\put(9,27){\makebox(0,0)[r]{\scriptsize $0$}}
\put(10,34.5){\line(1,0){1}}
\put(9,34.5){\makebox(0,0)[r]{\scriptsize $2$}}
\put(24,44.5){\makebox(0,0)[b]{\scriptsize $y=0,\ z=0$}}
\put(24,6){\makebox(0,0)[t]{\scriptsize Re $x$}}
\put(1,27){\makebox(0,0)[r]{\scriptsize Im $x$}}
\put(10.43,27){\circle{1.2}}
\put(10.56,27){\circle{1.2}}
\put(10.78,27){\circle{1.2}}
\put(11.1,27){\circle{1.2}}
\put(11.52,27){\circle{1.2}}
\put(12.05,27){\circle{1.2}}
\put(12.68,27){\circle{1.2}}
\put(13.43,27){\circle{1.2}}
\put(14.3,27){\circle{1.2}}
\put(15.29,27){\circle{1.2}}
\put(16.42,27){\circle{1.2}}
\put(17.69,27){\circle{1.2}}
\put(19.12,27){\circle{1.2}}
\put(20.73,27){\circle{1.2}}
\put(22.55,27){\circle{1.2}}
\put(24.61,27){\circle{1.2}}
\put(26.98,27){\circle{1.2}}
\put(29.73,27){\circle{1.2}}
\put(33.05,27){\circle{1.2}}
\put(37.4,27){\circle{1.2}}
\put(47,12){\line(1,0){28}}
\put(47,42){\line(1,0){28}}
\put(47,12){\line(0,1){30}}
\put(75,12){\line(0,1){30}}
\put(47,27){\line(1,0){0.5}}
\put(48.2,27){\line(1,0){0.5}}
\put(49.4,27){\line(1,0){0.5}}
\put(50.6,27){\line(1,0){0.5}}
\put(51.8,27){\line(1,0){0.5}}
\put(53,27){\line(1,0){0.5}}
\put(54.2,27){\line(1,0){0.5}}
\put(55.4,27){\line(1,0){0.5}}
\put(56.6,27){\line(1,0){0.5}}
\put(57.8,27){\line(1,0){0.5}}
\put(59,27){\line(1,0){0.5}}
\put(60.2,27){\line(1,0){0.5}}
\put(61.4,27){\line(1,0){0.5}}
\put(62.6,27){\line(1,0){0.5}}
\put(63.8,27){\line(1,0){0.5}}
\put(65,27){\line(1,0){0.5}}
\put(66.2,27){\line(1,0){0.5}}
\put(67.4,27){\line(1,0){0.5}}
\put(68.6,27){\line(1,0){0.5}}
\put(69.8,27){\line(1,0){0.5}}
\put(71,27){\line(1,0){0.5}}
\put(72.2,27){\line(1,0){0.5}}
\put(73.4,27){\line(1,0){0.5}}
\put(74.6,27){\line(1,0){0.5}}
\put(47.41,12){\line(0,1){0.5}}
\put(47.41,13.2){\line(0,1){0.5}}
\put(47.41,14.4){\line(0,1){0.5}}
\put(47.41,15.6){\line(0,1){0.5}}
\put(47.41,16.8){\line(0,1){0.5}}
\put(47.41,18){\line(0,1){0.5}}
\put(47.41,19.2){\line(0,1){0.5}}
\put(47.41,20.4){\line(0,1){0.5}}
\put(47.41,21.6){\line(0,1){0.5}}
\put(47.41,22.8){\line(0,1){0.5}}
\put(47.41,24){\line(0,1){0.5}}
\put(47.41,25.2){\line(0,1){0.5}}
\put(47.41,26.4){\line(0,1){0.5}}
\put(47.41,27.6){\line(0,1){0.5}}
\put(47.41,28.8){\line(0,1){0.5}}
\put(47.41,30){\line(0,1){0.5}}
\put(47.41,31.2){\line(0,1){0.5}}
\put(47.41,32.4){\line(0,1){0.5}}
\put(47.41,33.6){\line(0,1){0.5}}
\put(47.41,34.8){\line(0,1){0.5}}
\put(47.41,36){\line(0,1){0.5}}
\put(47.41,37.2){\line(0,1){0.5}}
\put(47.41,38.4){\line(0,1){0.5}}
\put(47.41,39.6){\line(0,1){0.5}}
\put(47.41,40.8){\line(0,1){0.5}}
\put(47.41,12){\line(0,1){1}}
\put(47.41,10.5){\makebox(0,0)[t]{\scriptsize $0$}}
\put(57.55,12){\line(0,1){1}}
\put(57.55,10.5){\makebox(0,0)[t]{\scriptsize $25$}}
\put(67.7,12){\line(0,1){1}}
\put(67.7,10.5){\makebox(0,0)[t]{\scriptsize $50$}}
\put(47,19.5){\line(1,0){1}}
\put(46,19.5){\makebox(0,0)[r]{\scriptsize $-2$}}
\put(47,27){\line(1,0){1}}
\put(46,27){\makebox(0,0)[r]{\scriptsize $0$}}
\put(47,34.5){\line(1,0){1}}
\put(46,34.5){\makebox(0,0)[r]{\scriptsize $2$}}
\put(61,44.5){\makebox(0,0)[b]{\scriptsize $y=0.3,\ z=0$}}
\put(61,6){\makebox(0,0)[t]{\scriptsize Re $x$}}
\put(47.46,15.61){\circle{1.2}}
\put(47.46,38.39){\circle{1.2}}
\put(48.4,18.96){\circle{1.2}}
\put(48.4,35.04){\circle{1.2}}
\put(49.06,23.85){\circle{1.2}}
\put(49.06,30.15){\circle{1.2}}
\put(49.64,27){\circle{1.2}}
\put(50.36,27){\circle{1.2}}
\put(51.22,27){\circle{1.2}}
\put(52.21,27){\circle{1.2}}
\put(53.33,27){\circle{1.2}}
\put(54.59,27){\circle{1.2}}
\put(56.02,27){\circle{1.2}}
\put(57.63,27){\circle{1.2}}
\put(59.44,27){\circle{1.2}}
\put(61.5,27){\circle{1.2}}
\put(63.86,27){\circle{1.2}}
\put(66.61,27){\circle{1.2}}
\put(69.93,27){\circle{1.2}}
\put(74.27,27){\circle{1.2}}
\put(84,12){\line(1,0){28}}
\put(84,42){\line(1,0){28}}
\put(84,12){\line(0,1){30}}
\put(112,12){\line(0,1){30}}
\put(84,27){\line(1,0){0.5}}
\put(85.2,27){\line(1,0){0.5}}
\put(86.4,27){\line(1,0){0.5}}
\put(87.6,27){\line(1,0){0.5}}
\put(88.8,27){\line(1,0){0.5}}
\put(90,27){\line(1,0){0.5}}
\put(91.2,27){\line(1,0){0.5}}
\put(92.4,27){\line(1,0){0.5}}
\put(93.6,27){\line(1,0){0.5}}
\put(94.8,27){\line(1,0){0.5}}
\put(96,27){\line(1,0){0.5}}
\put(97.2,27){\line(1,0){0.5}}
\put(98.4,27){\line(1,0){0.5}}
\put(99.6,27){\line(1,0){0.5}}
\put(100.8,27){\line(1,0){0.5}}
\put(102,27){\line(1,0){0.5}}
\put(103.2,27){\line(1,0){0.5}}
\put(104.4,27){\line(1,0){0.5}}
\put(105.6,27){\line(1,0){0.5}}
\put(106.8,27){\line(1,0){0.5}}
\put(108,27){\line(1,0){0.5}}
\put(109.2,27){\line(1,0){0.5}}
\put(110.4,27){\line(1,0){0.5}}
\put(111.6,27){\line(1,0){0.5}}
\put(85.92,12){\line(0,1){0.5}}
\put(85.92,13.2){\line(0,1){0.5}}
\put(85.92,14.4){\line(0,1){0.5}}
\put(85.92,15.6){\line(0,1){0.5}}
\put(85.92,16.8){\line(0,1){0.5}}
\put(85.92,18){\line(0,1){0.5}}
\put(85.92,19.2){\line(0,1){0.5}}
\put(85.92,20.4){\line(0,1){0.5}}
\put(85.92,21.6){\line(0,1){0.5}}
\put(85.92,22.8){\line(0,1){0.5}}
\put(85.92,24){\line(0,1){0.5}}
\put(85.92,25.2){\line(0,1){0.5}}
\put(85.92,26.4){\line(0,1){0.5}}
\put(85.92,27.6){\line(0,1){0.5}}
\put(85.92,28.8){\line(0,1){0.5}}
\put(85.92,30){\line(0,1){0.5}}
\put(85.92,31.2){\line(0,1){0.5}}
\put(85.92,32.4){\line(0,1){0.5}}
\put(85.92,33.6){\line(0,1){0.5}}
\put(85.92,34.8){\line(0,1){0.5}}
\put(85.92,36){\line(0,1){0.5}}
\put(85.92,37.2){\line(0,1){0.5}}
\put(85.92,38.4){\line(0,1){0.5}}
\put(85.92,39.6){\line(0,1){0.5}}
\put(85.92,40.8){\line(0,1){0.5}}
\put(85.92,12){\line(0,1){1}}
\put(85.92,10.5){\makebox(0,0)[t]{\scriptsize $0$}}
\put(95.51,12){\line(0,1){1}}
\put(95.51,10.5){\makebox(0,0)[t]{\scriptsize $25$}}
\put(105.1,12){\line(0,1){1}}
\put(105.1,10.5){\makebox(0,0)[t]{\scriptsize $50$}}
\put(84,19.5){\line(1,0){1}}
\put(83,19.5){\makebox(0,0)[r]{\scriptsize $-2$}}
\put(84,27){\line(1,0){1}}
\put(83,27){\makebox(0,0)[r]{\scriptsize $0$}}
\put(84,34.5){\line(1,0){1}}
\put(83,34.5){\makebox(0,0)[r]{\scriptsize $2$}}
\put(98,44.5){\makebox(0,0)[b]{\scriptsize $y=0,\ z=0.3$}}
\put(98,6){\makebox(0,0)[t]{\scriptsize Re $x$}}
\put(84.47,27){\circle{1.2}}
\put(85.44,27){\circle{1.2}}
\put(86.22,27){\circle{1.2}}
\put(86.91,27){\circle{1.2}}
\put(87.52,27){\circle{1.2}}
\put(88.07,27){\circle{1.2}}
\put(88.52,27){\circle{1.2}}
\put(89.03,27){\circle{1.2}}
\put(89.75,27){\circle{1.2}}
\put(90.63,27){\circle{1.2}}
\put(91.65,27){\circle{1.2}}
\put(92.83,27){\circle{1.2}}
\put(94.16,27){\circle{1.2}}
\put(95.66,27){\circle{1.2}}
\put(97.37,27){\circle{1.2}}
\put(99.3,27){\circle{1.2}}
\put(101.53,27){\circle{1.2}}
\put(104.12,27){\circle{1.2}}
\put(107.25,27){\circle{1.2}}
\put(111.36,27){\circle{1.2}}
\put(121,12){\line(1,0){28}}
\put(121,42){\line(1,0){28}}
\put(121,12){\line(0,1){30}}
\put(149,12){\line(0,1){30}}
\put(121,27){\line(1,0){0.5}}
\put(122.2,27){\line(1,0){0.5}}
\put(123.4,27){\line(1,0){0.5}}
\put(124.6,27){\line(1,0){0.5}}
\put(125.8,27){\line(1,0){0.5}}
\put(127,27){\line(1,0){0.5}}
\put(128.2,27){\line(1,0){0.5}}
\put(129.4,27){\line(1,0){0.5}}
\put(130.6,27){\line(1,0){0.5}}
\put(131.8,27){\line(1,0){0.5}}
\put(133,27){\line(1,0){0.5}}
\put(134.2,27){\line(1,0){0.5}}
\put(135.4,27){\line(1,0){0.5}}
\put(136.6,27){\line(1,0){0.5}}
\put(137.8,27){\line(1,0){0.5}}
\put(139,27){\line(1,0){0.5}}
\put(140.2,27){\line(1,0){0.5}}
\put(141.4,27){\line(1,0){0.5}}
\put(142.6,27){\line(1,0){0.5}}
\put(143.8,27){\line(1,0){0.5}}
\put(145,27){\line(1,0){0.5}}
\put(146.2,27){\line(1,0){0.5}}
\put(147.4,27){\line(1,0){0.5}}
\put(148.6,27){\line(1,0){0.5}}
\put(122.18,12){\line(0,1){0.5}}
\put(122.18,13.2){\line(0,1){0.5}}
\put(122.18,14.4){\line(0,1){0.5}}
\put(122.18,15.6){\line(0,1){0.5}}
\put(122.18,16.8){\line(0,1){0.5}}
\put(122.18,18){\line(0,1){0.5}}
\put(122.18,19.2){\line(0,1){0.5}}
\put(122.18,20.4){\line(0,1){0.5}}
\put(122.18,21.6){\line(0,1){0.5}}
\put(122.18,22.8){\line(0,1){0.5}}
\put(122.18,24){\line(0,1){0.5}}
\put(122.18,25.2){\line(0,1){0.5}}
\put(122.18,26.4){\line(0,1){0.5}}
\put(122.18,27.6){\line(0,1){0.5}}
\put(122.18,28.8){\line(0,1){0.5}}
\put(122.18,30){\line(0,1){0.5}}
\put(122.18,31.2){\line(0,1){0.5}}
\put(122.18,32.4){\line(0,1){0.5}}
\put(122.18,33.6){\line(0,1){0.5}}
\put(122.18,34.8){\line(0,1){0.5}}
\put(122.18,36){\line(0,1){0.5}}
\put(122.18,37.2){\line(0,1){0.5}}
\put(122.18,38.4){\line(0,1){0.5}}
\put(122.18,39.6){\line(0,1){0.5}}
\put(122.18,40.8){\line(0,1){0.5}}
\put(122.18,12){\line(0,1){1}}
\put(122.18,10.5){\makebox(0,0)[t]{\scriptsize $0$}}
\put(132.04,12){\line(0,1){1}}
\put(132.04,10.5){\makebox(0,0)[t]{\scriptsize $25$}}
\put(141.9,12){\line(0,1){1}}
\put(141.9,10.5){\makebox(0,0)[t]{\scriptsize $50$}}
\put(121,19.5){\line(1,0){1}}
\put(120,19.5){\makebox(0,0)[r]{\scriptsize $-2$}}
\put(121,27){\line(1,0){1}}
\put(120,27){\makebox(0,0)[r]{\scriptsize $0$}}
\put(121,34.5){\line(1,0){1}}
\put(120,34.5){\makebox(0,0)[r]{\scriptsize $2$}}
\put(135,44.5){\makebox(0,0)[b]{\scriptsize $y=0.3,\ z=0.3$}}
\put(135,6){\makebox(0,0)[t]{\scriptsize Re $x$}}
\put(121.62,23.41){\circle{1.2}}
\put(121.62,30.59){\circle{1.2}}
\put(122.8,27){\circle{1.2}}
\put(123.28,27){\circle{1.2}}
\put(123.94,27){\circle{1.2}}
\put(124.46,27){\circle{1.2}}
\put(124.83,27){\circle{1.2}}
\put(125.29,27){\circle{1.2}}
\put(126.03,27){\circle{1.2}}
\put(126.94,27){\circle{1.2}}
\put(127.98,27){\circle{1.2}}
\put(129.19,27){\circle{1.2}}
\put(130.55,27){\circle{1.2}}
\put(132.1,27){\circle{1.2}}
\put(133.84,27){\circle{1.2}}
\put(135.83,27){\circle{1.2}}
\put(138.11,27){\circle{1.2}}
\put(140.78,27){\circle{1.2}}
\put(144,27){\circle{1.2}}
\put(148.21,27){\circle{1.2}}
\end{picture}
\caption{Zeros of ${}_{eH}L_{20}(x,y,z)$ in the complex $x$-plane, $r=2$, $q=3$.}\label{fig3}
\end{figure}
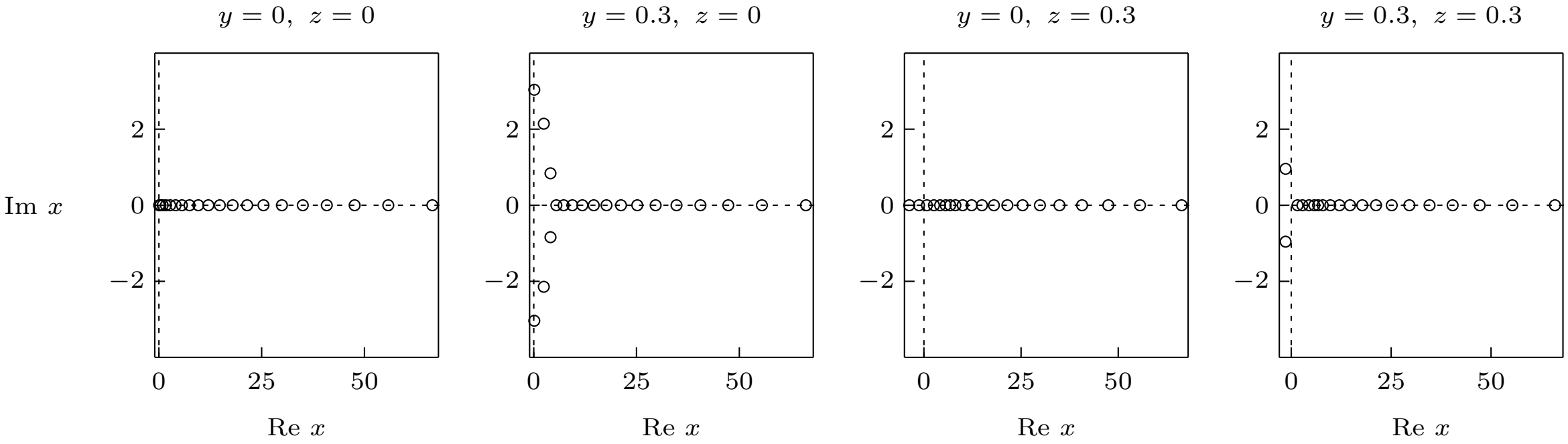

Consider the Hermite member first. When $y=0.3$ and $z=0$, only powers of $x$ with the parity of
$n$ occur, so the set of zeros is symmetric about both axes; the zeros leave the real line and
gather near two horizontal lines and a short stretch of the imaginary axis. Taking $z=0.3$ breaks
the symmetry $x\mapsto-x$, and the zeros line up along three curves that look like rays. We believe
this reflects the cubic term contributed by the Gould--Hopper part when $q=3$, but we have no proof.
The Laguerre member is again more conservative: its large zeros stay on the positive real axis, and
only a few small ones near the origin move into the complex plane.

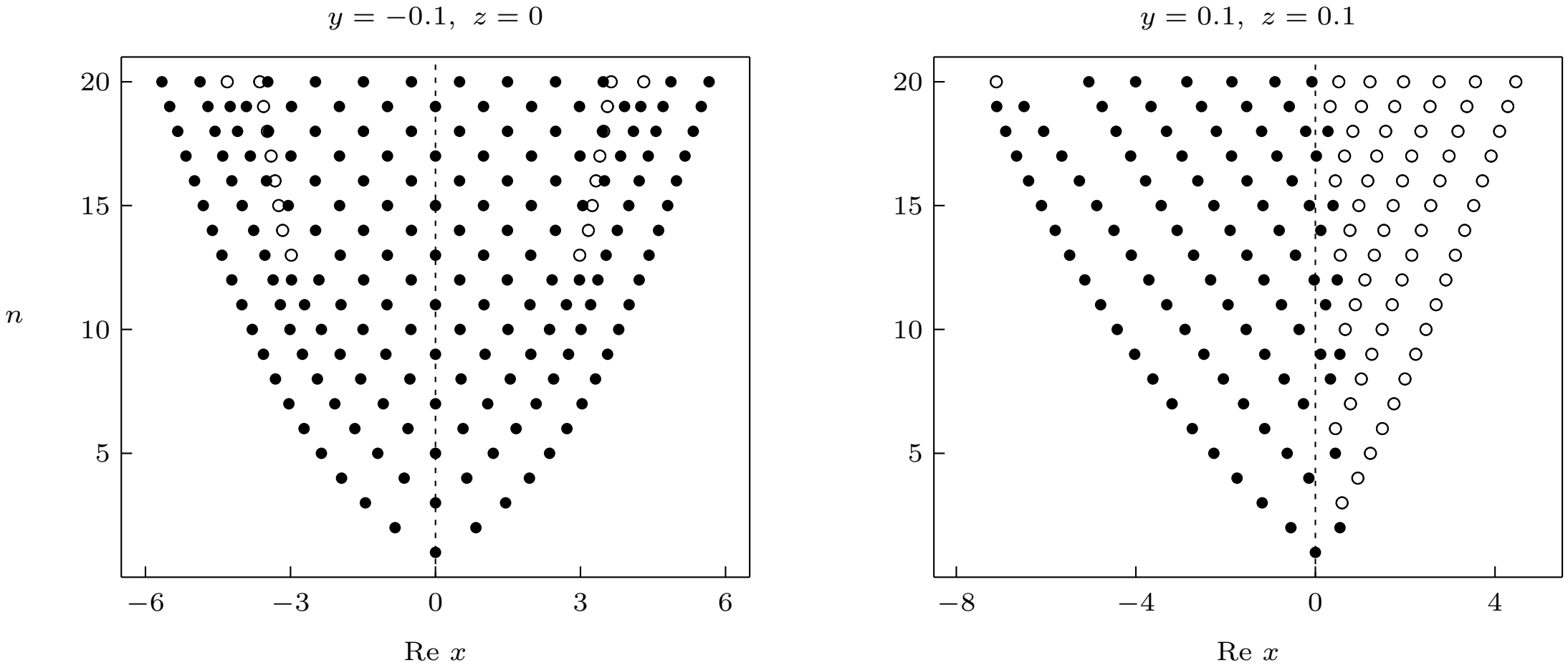
\begin{figure}[ht]
\centering
\setlength{\unitlength}{1mm}
\begin{picture}(150,70)
\put(14,12){\line(1,0){58}}
\put(14,60){\line(1,0){58}}
\put(14,12){\line(0,1){48}}
\put(72,12){\line(0,1){48}}
\put(43,12){\line(0,1){0.5}}
\put(43,13.2){\line(0,1){0.5}}
\put(43,14.4){\line(0,1){0.5}}
\put(43,15.6){\line(0,1){0.5}}
\put(43,16.8){\line(0,1){0.5}}
\put(43,18){\line(0,1){0.5}}
\put(43,19.2){\line(0,1){0.5}}
\put(43,20.4){\line(0,1){0.5}}
\put(43,21.6){\line(0,1){0.5}}
\put(43,22.8){\line(0,1){0.5}}
\put(43,24){\line(0,1){0.5}}
\put(43,25.2){\line(0,1){0.5}}
\put(43,26.4){\line(0,1){0.5}}
\put(43,27.6){\line(0,1){0.5}}
\put(43,28.8){\line(0,1){0.5}}
\put(43,30){\line(0,1){0.5}}
\put(43,31.2){\line(0,1){0.5}}
\put(43,32.4){\line(0,1){0.5}}
\put(43,33.6){\line(0,1){0.5}}
\put(43,34.8){\line(0,1){0.5}}
\put(43,36){\line(0,1){0.5}}
\put(43,37.2){\line(0,1){0.5}}
\put(43,38.4){\line(0,1){0.5}}
\put(43,39.6){\line(0,1){0.5}}
\put(43,40.8){\line(0,1){0.5}}
\put(43,42){\line(0,1){0.5}}
\put(43,43.2){\line(0,1){0.5}}
\put(43,44.4){\line(0,1){0.5}}
\put(43,45.6){\line(0,1){0.5}}
\put(43,46.8){\line(0,1){0.5}}
\put(43,48){\line(0,1){0.5}}
\put(43,49.2){\line(0,1){0.5}}
\put(43,50.4){\line(0,1){0.5}}
\put(43,51.6){\line(0,1){0.5}}
\put(43,52.8){\line(0,1){0.5}}
\put(43,54){\line(0,1){0.5}}
\put(43,55.2){\line(0,1){0.5}}
\put(43,56.4){\line(0,1){0.5}}
\put(43,57.6){\line(0,1){0.5}}
\put(43,58.8){\line(0,1){0.5}}
\put(16.23,12){\line(0,1){1}}
\put(16.23,10.5){\makebox(0,0)[t]{\scriptsize $-6$}}
\put(29.62,12){\line(0,1){1}}
\put(29.62,10.5){\makebox(0,0)[t]{\scriptsize $-3$}}
\put(43,12){\line(0,1){1}}
\put(43,10.5){\makebox(0,0)[t]{\scriptsize $0$}}
\put(56.38,12){\line(0,1){1}}
\put(56.38,10.5){\makebox(0,0)[t]{\scriptsize $3$}}
\put(69.77,12){\line(0,1){1}}
\put(69.77,10.5){\makebox(0,0)[t]{\scriptsize $6$}}
\put(14,23.43){\line(1,0){1}}
\put(13,23.43){\makebox(0,0)[r]{\scriptsize $5$}}
\put(14,34.86){\line(1,0){1}}
\put(13,34.86){\makebox(0,0)[r]{\scriptsize $10$}}
\put(14,46.29){\line(1,0){1}}
\put(13,46.29){\makebox(0,0)[r]{\scriptsize $15$}}
\put(14,57.71){\line(1,0){1}}
\put(13,57.71){\makebox(0,0)[r]{\scriptsize $20$}}
\put(43,62.5){\makebox(0,0)[b]{\scriptsize $y=-0.1,\ z=0$}}
\put(43,6){\makebox(0,0)[t]{\scriptsize Re $x$}}
\put(5,36){\makebox(0,0)[r]{\scriptsize $n$}}
\put(43,14.29){\circle*{1}}
\put(39.27,16.57){\circle*{1}}
\put(46.73,16.57){\circle*{1}}
\put(36.53,18.86){\circle*{1}}
\put(43,18.86){\circle*{1}}
\put(49.47,18.86){\circle*{1}}
\put(34.33,21.14){\circle*{1}}
\put(40.11,21.14){\circle*{1}}
\put(45.89,21.14){\circle*{1}}
\put(51.67,21.14){\circle*{1}}
\put(32.47,23.43){\circle*{1}}
\put(37.67,23.43){\circle*{1}}
\put(43,23.43){\circle*{1}}
\put(48.33,23.43){\circle*{1}}
\put(53.53,23.43){\circle*{1}}
\put(30.87,25.71){\circle*{1}}
\put(35.56,25.71){\circle*{1}}
\put(40.46,25.71){\circle*{1}}
\put(45.54,25.71){\circle*{1}}
\put(50.44,25.71){\circle*{1}}
\put(55.13,25.71){\circle*{1}}
\put(29.47,28){\circle*{1}}
\put(33.71,28){\circle*{1}}
\put(38.18,28){\circle*{1}}
\put(43,28){\circle*{1}}
\put(47.82,28){\circle*{1}}
\put(52.29,28){\circle*{1}}
\put(56.53,28){\circle*{1}}
\put(28.23,30.29){\circle*{1}}
\put(32.1,30.29){\circle*{1}}
\put(36.1,30.29){\circle*{1}}
\put(40.64,30.29){\circle*{1}}
\put(45.36,30.29){\circle*{1}}
\put(49.9,30.29){\circle*{1}}
\put(53.9,30.29){\circle*{1}}
\put(57.77,30.29){\circle*{1}}
\put(27.12,32.57){\circle*{1}}
\put(30.72,32.57){\circle*{1}}
\put(34.2,32.57){\circle*{1}}
\put(38.42,32.57){\circle*{1}}
\put(43,32.57){\circle*{1}}
\put(47.58,32.57){\circle*{1}}
\put(51.8,32.57){\circle*{1}}
\put(55.28,32.57){\circle*{1}}
\put(58.88,32.57){\circle*{1}}
\put(26.09,34.86){\circle*{1}}
\put(29.57,34.86){\circle*{1}}
\put(32.47,34.86){\circle*{1}}
\put(36.31,34.86){\circle*{1}}
\put(40.73,34.86){\circle*{1}}
\put(45.27,34.86){\circle*{1}}
\put(49.69,34.86){\circle*{1}}
\put(53.53,34.86){\circle*{1}}
\put(56.43,34.86){\circle*{1}}
\put(59.91,34.86){\circle*{1}}
\put(25.13,37.14){\circle*{1}}
\put(28.68,37.14){\circle*{1}}
\put(30.92,37.14){\circle*{1}}
\put(34.28,37.14){\circle*{1}}
\put(38.52,37.14){\circle*{1}}
\put(43,37.14){\circle*{1}}
\put(47.48,37.14){\circle*{1}}
\put(51.72,37.14){\circle*{1}}
\put(55.08,37.14){\circle*{1}}
\put(57.32,37.14){\circle*{1}}
\put(60.87,37.14){\circle*{1}}
\put(24.2,39.43){\circle*{1}}
\put(28.01,39.43){\circle*{1}}
\put(29.71,39.43){\circle*{1}}
\put(32.24,39.43){\circle*{1}}
\put(36.37,39.43){\circle*{1}}
\put(40.76,39.43){\circle*{1}}
\put(45.24,39.43){\circle*{1}}
\put(49.63,39.43){\circle*{1}}
\put(53.76,39.43){\circle*{1}}
\put(56.29,39.43){\circle*{1}}
\put(57.99,39.43){\circle*{1}}
\put(61.8,39.43){\circle*{1}}
\put(23.29,41.71){\circle*{1}}
\put(27.25,41.71){\circle*{1}}
\put(29.69,41.71){\circle{1.2}}
\put(29.69,41.71){\circle{1.2}}
\put(34.21,41.71){\circle*{1}}
\put(38.56,41.71){\circle*{1}}
\put(43,41.71){\circle*{1}}
\put(47.44,41.71){\circle*{1}}
\put(51.79,41.71){\circle*{1}}
\put(56.31,41.71){\circle{1.2}}
\put(56.31,41.71){\circle{1.2}}
\put(58.75,41.71){\circle*{1}}
\put(62.71,41.71){\circle*{1}}
\put(22.41,44){\circle*{1}}
\put(26.22,44){\circle*{1}}
\put(28.89,44){\circle{1.2}}
\put(28.89,44){\circle{1.2}}
\put(31.93,44){\circle*{1}}
\put(36.36,44){\circle*{1}}
\put(40.78,44){\circle*{1}}
\put(45.22,44){\circle*{1}}
\put(49.64,44){\circle*{1}}
\put(54.07,44){\circle*{1}}
\put(57.11,44){\circle{1.2}}
\put(57.11,44){\circle{1.2}}
\put(59.78,44){\circle*{1}}
\put(63.59,44){\circle*{1}}
\put(21.57,46.29){\circle*{1}}
\put(25.16,46.29){\circle*{1}}
\put(28.53,46.29){\circle{1.2}}
\put(28.53,46.29){\circle{1.2}}
\put(29.41,46.29){\circle*{1}}
\put(34.15,46.29){\circle*{1}}
\put(38.57,46.29){\circle*{1}}
\put(43,46.29){\circle*{1}}
\put(47.43,46.29){\circle*{1}}
\put(51.85,46.29){\circle*{1}}
\put(56.59,46.29){\circle*{1}}
\put(57.47,46.29){\circle{1.2}}
\put(57.47,46.29){\circle{1.2}}
\put(60.84,46.29){\circle*{1}}
\put(64.43,46.29){\circle*{1}}
\put(20.76,48.57){\circle*{1}}
\put(24.2,48.57){\circle*{1}}
\put(27.4,48.57){\circle*{1}}
\put(28.19,48.57){\circle{1.2}}
\put(28.19,48.57){\circle{1.2}}
\put(31.9,48.57){\circle*{1}}
\put(36.36,48.57){\circle*{1}}
\put(40.78,48.57){\circle*{1}}
\put(45.22,48.57){\circle*{1}}
\put(49.64,48.57){\circle*{1}}
\put(54.1,48.57){\circle*{1}}
\put(57.81,48.57){\circle{1.2}}
\put(57.81,48.57){\circle{1.2}}
\put(58.6,48.57){\circle*{1}}
\put(61.8,48.57){\circle*{1}}
\put(65.24,48.57){\circle*{1}}
\put(19.97,50.86){\circle*{1}}
\put(23.36,50.86){\circle*{1}}
\put(25.91,50.86){\circle*{1}}
\put(27.83,50.86){\circle{1.2}}
\put(27.83,50.86){\circle{1.2}}
\put(29.66,50.86){\circle*{1}}
\put(34.14,50.86){\circle*{1}}
\put(38.57,50.86){\circle*{1}}
\put(43,50.86){\circle*{1}}
\put(47.43,50.86){\circle*{1}}
\put(51.86,50.86){\circle*{1}}
\put(56.34,50.86){\circle*{1}}
\put(58.17,50.86){\circle{1.2}}
\put(58.17,50.86){\circle{1.2}}
\put(60.09,50.86){\circle*{1}}
\put(62.64,50.86){\circle*{1}}
\put(66.03,50.86){\circle*{1}}
\put(19.21,53.14){\circle*{1}}
\put(22.65,53.14){\circle*{1}}
\put(24.73,53.14){\circle*{1}}
\put(27.48,53.14){\circle{1.2}}
\put(27.48,53.14){\circle{1.2}}
\put(27.59,53.14){\circle*{1}}
\put(31.91,53.14){\circle*{1}}
\put(36.35,53.14){\circle*{1}}
\put(40.78,53.14){\circle*{1}}
\put(45.22,53.14){\circle*{1}}
\put(49.65,53.14){\circle*{1}}
\put(54.09,53.14){\circle*{1}}
\put(58.41,53.14){\circle*{1}}
\put(58.52,53.14){\circle{1.2}}
\put(58.52,53.14){\circle{1.2}}
\put(61.27,53.14){\circle*{1}}
\put(63.35,53.14){\circle*{1}}
\put(66.79,53.14){\circle*{1}}
\put(18.47,55.43){\circle*{1}}
\put(22,55.43){\circle*{1}}
\put(24.05,55.43){\circle*{1}}
\put(25.55,55.43){\circle*{1}}
\put(27.13,55.43){\circle{1.2}}
\put(27.13,55.43){\circle{1.2}}
\put(29.71,55.43){\circle*{1}}
\put(34.13,55.43){\circle*{1}}
\put(38.57,55.43){\circle*{1}}
\put(43,55.43){\circle*{1}}
\put(47.43,55.43){\circle*{1}}
\put(51.87,55.43){\circle*{1}}
\put(56.29,55.43){\circle*{1}}
\put(58.87,55.43){\circle{1.2}}
\put(58.87,55.43){\circle{1.2}}
\put(60.45,55.43){\circle*{1}}
\put(61.95,55.43){\circle*{1}}
\put(64,55.43){\circle*{1}}
\put(67.53,55.43){\circle*{1}}
\put(17.75,57.71){\circle*{1}}
\put(21.27,57.71){\circle*{1}}
\put(23.78,57.71){\circle{1.2}}
\put(23.78,57.71){\circle{1.2}}
\put(26.78,57.71){\circle{1.2}}
\put(26.78,57.71){\circle{1.2}}
\put(27.52,57.71){\circle*{1}}
\put(31.92,57.71){\circle*{1}}
\put(36.35,57.71){\circle*{1}}
\put(40.78,57.71){\circle*{1}}
\put(45.22,57.71){\circle*{1}}
\put(49.65,57.71){\circle*{1}}
\put(54.08,57.71){\circle*{1}}
\put(58.48,57.71){\circle*{1}}
\put(59.22,57.71){\circle{1.2}}
\put(59.22,57.71){\circle{1.2}}
\put(62.22,57.71){\circle{1.2}}
\put(62.22,57.71){\circle{1.2}}
\put(64.73,57.71){\circle*{1}}
\put(68.25,57.71){\circle*{1}}
\put(89,12){\line(1,0){58}}
\put(89,60){\line(1,0){58}}
\put(89,12){\line(0,1){48}}
\put(147,12){\line(0,1){48}}
\put(124.21,12){\line(0,1){0.5}}
\put(124.21,13.2){\line(0,1){0.5}}
\put(124.21,14.4){\line(0,1){0.5}}
\put(124.21,15.6){\line(0,1){0.5}}
\put(124.21,16.8){\line(0,1){0.5}}
\put(124.21,18){\line(0,1){0.5}}
\put(124.21,19.2){\line(0,1){0.5}}
\put(124.21,20.4){\line(0,1){0.5}}
\put(124.21,21.6){\line(0,1){0.5}}
\put(124.21,22.8){\line(0,1){0.5}}
\put(124.21,24){\line(0,1){0.5}}
\put(124.21,25.2){\line(0,1){0.5}}
\put(124.21,26.4){\line(0,1){0.5}}
\put(124.21,27.6){\line(0,1){0.5}}
\put(124.21,28.8){\line(0,1){0.5}}
\put(124.21,30){\line(0,1){0.5}}
\put(124.21,31.2){\line(0,1){0.5}}
\put(124.21,32.4){\line(0,1){0.5}}
\put(124.21,33.6){\line(0,1){0.5}}
\put(124.21,34.8){\line(0,1){0.5}}
\put(124.21,36){\line(0,1){0.5}}
\put(124.21,37.2){\line(0,1){0.5}}
\put(124.21,38.4){\line(0,1){0.5}}
\put(124.21,39.6){\line(0,1){0.5}}
\put(124.21,40.8){\line(0,1){0.5}}
\put(124.21,42){\line(0,1){0.5}}
\put(124.21,43.2){\line(0,1){0.5}}
\put(124.21,44.4){\line(0,1){0.5}}
\put(124.21,45.6){\line(0,1){0.5}}
\put(124.21,46.8){\line(0,1){0.5}}
\put(124.21,48){\line(0,1){0.5}}
\put(124.21,49.2){\line(0,1){0.5}}
\put(124.21,50.4){\line(0,1){0.5}}
\put(124.21,51.6){\line(0,1){0.5}}
\put(124.21,52.8){\line(0,1){0.5}}
\put(124.21,54){\line(0,1){0.5}}
\put(124.21,55.2){\line(0,1){0.5}}
\put(124.21,56.4){\line(0,1){0.5}}
\put(124.21,57.6){\line(0,1){0.5}}
\put(124.21,58.8){\line(0,1){0.5}}
\put(91.07,12){\line(0,1){1}}
\put(91.07,10.5){\makebox(0,0)[t]{\scriptsize $-8$}}
\put(107.64,12){\line(0,1){1}}
\put(107.64,10.5){\makebox(0,0)[t]{\scriptsize $-4$}}
\put(124.21,12){\line(0,1){1}}
\put(124.21,10.5){\makebox(0,0)[t]{\scriptsize $0$}}
\put(140.79,12){\line(0,1){1}}
\put(140.79,10.5){\makebox(0,0)[t]{\scriptsize $4$}}
\put(89,23.43){\line(1,0){1}}
\put(88,23.43){\makebox(0,0)[r]{\scriptsize $5$}}
\put(89,34.86){\line(1,0){1}}
\put(88,34.86){\makebox(0,0)[r]{\scriptsize $10$}}
\put(89,46.29){\line(1,0){1}}
\put(88,46.29){\makebox(0,0)[r]{\scriptsize $15$}}
\put(89,57.71){\line(1,0){1}}
\put(88,57.71){\makebox(0,0)[r]{\scriptsize $20$}}
\put(118,62.5){\makebox(0,0)[b]{\scriptsize $y=0.1,\ z=0.1$}}
\put(118,6){\makebox(0,0)[t]{\scriptsize Re $x$}}
\put(124.21,14.29){\circle*{1}}
\put(121.95,16.57){\circle*{1}}
\put(126.48,16.57){\circle*{1}}
\put(119.3,18.86){\circle*{1}}
\put(126.67,18.86){\circle{1.2}}
\put(126.67,18.86){\circle{1.2}}
\put(116.98,21.14){\circle*{1}}
\put(123.61,21.14){\circle*{1}}
\put(128.13,21.14){\circle{1.2}}
\put(128.13,21.14){\circle{1.2}}
\put(114.84,23.43){\circle*{1}}
\put(121.61,23.43){\circle*{1}}
\put(126.05,23.43){\circle*{1}}
\put(129.29,23.43){\circle{1.2}}
\put(129.29,23.43){\circle{1.2}}
\put(112.85,25.71){\circle*{1}}
\put(119.53,25.71){\circle*{1}}
\put(126.06,25.71){\circle{1.2}}
\put(126.06,25.71){\circle{1.2}}
\put(130.39,25.71){\circle{1.2}}
\put(130.39,25.71){\circle{1.2}}
\put(110.98,28){\circle*{1}}
\put(117.58,28){\circle*{1}}
\put(123.11,28){\circle*{1}}
\put(127.45,28){\circle{1.2}}
\put(127.45,28){\circle{1.2}}
\put(131.46,28){\circle{1.2}}
\put(131.46,28){\circle{1.2}}
\put(109.21,30.29){\circle*{1}}
\put(115.72,30.29){\circle*{1}}
\put(121.33,30.29){\circle*{1}}
\put(125.6,30.29){\circle*{1}}
\put(128.45,30.29){\circle{1.2}}
\put(128.45,30.29){\circle{1.2}}
\put(132.48,30.29){\circle{1.2}}
\put(132.48,30.29){\circle{1.2}}
\put(107.53,32.57){\circle*{1}}
\put(113.92,32.57){\circle*{1}}
\put(119.54,32.57){\circle*{1}}
\put(124.7,32.57){\circle*{1}}
\put(126.47,32.57){\circle*{1}}
\put(129.42,32.57){\circle{1.2}}
\put(129.42,32.57){\circle{1.2}}
\put(133.47,32.57){\circle{1.2}}
\put(133.47,32.57){\circle{1.2}}
\put(105.92,34.86){\circle*{1}}
\put(112.18,34.86){\circle*{1}}
\put(117.82,34.86){\circle*{1}}
\put(122.71,34.86){\circle*{1}}
\put(126.97,34.86){\circle{1.2}}
\put(126.97,34.86){\circle{1.2}}
\put(130.37,34.86){\circle{1.2}}
\put(130.37,34.86){\circle{1.2}}
\put(134.42,34.86){\circle{1.2}}
\put(134.42,34.86){\circle{1.2}}
\put(104.39,37.14){\circle*{1}}
\put(110.49,37.14){\circle*{1}}
\put(116.15,37.14){\circle*{1}}
\put(121.08,37.14){\circle*{1}}
\put(125.15,37.14){\circle*{1}}
\put(127.9,37.14){\circle{1.2}}
\put(127.9,37.14){\circle{1.2}}
\put(131.3,37.14){\circle{1.2}}
\put(131.3,37.14){\circle{1.2}}
\put(135.35,37.14){\circle{1.2}}
\put(135.35,37.14){\circle{1.2}}
\put(102.93,39.43){\circle*{1}}
\put(108.84,39.43){\circle*{1}}
\put(114.54,39.43){\circle*{1}}
\put(119.46,39.43){\circle*{1}}
\put(124.1,39.43){\circle*{1}}
\put(126.23,39.43){\circle*{1}}
\put(128.78,39.43){\circle{1.2}}
\put(128.78,39.43){\circle{1.2}}
\put(132.21,39.43){\circle{1.2}}
\put(132.21,39.43){\circle{1.2}}
\put(136.25,39.43){\circle{1.2}}
\put(136.25,39.43){\circle{1.2}}
\put(101.53,41.71){\circle*{1}}
\put(107.22,41.71){\circle*{1}}
\put(112.97,41.71){\circle*{1}}
\put(117.89,41.71){\circle*{1}}
\put(122.37,41.71){\circle*{1}}
\put(126.51,41.71){\circle{1.2}}
\put(126.51,41.71){\circle{1.2}}
\put(129.65,41.71){\circle{1.2}}
\put(129.65,41.71){\circle{1.2}}
\put(133.11,41.71){\circle{1.2}}
\put(133.11,41.71){\circle{1.2}}
\put(137.13,41.71){\circle{1.2}}
\put(137.13,41.71){\circle{1.2}}
\put(100.2,44){\circle*{1}}
\put(105.62,44){\circle*{1}}
\put(111.45,44){\circle*{1}}
\put(116.34,44){\circle*{1}}
\put(120.87,44){\circle*{1}}
\put(124.71,44){\circle*{1}}
\put(127.4,44){\circle{1.2}}
\put(127.4,44){\circle{1.2}}
\put(130.53,44){\circle{1.2}}
\put(130.53,44){\circle{1.2}}
\put(133.99,44){\circle{1.2}}
\put(133.99,44){\circle{1.2}}
\put(137.99,44){\circle{1.2}}
\put(137.99,44){\circle{1.2}}
\put(98.93,46.29){\circle*{1}}
\put(104.03,46.29){\circle*{1}}
\put(109.98,46.29){\circle*{1}}
\put(114.84,46.29){\circle*{1}}
\put(119.37,46.29){\circle*{1}}
\put(123.66,46.29){\circle*{1}}
\put(125.84,46.29){\circle*{1}}
\put(128.22,46.29){\circle{1.2}}
\put(128.22,46.29){\circle{1.2}}
\put(131.39,46.29){\circle{1.2}}
\put(131.39,46.29){\circle{1.2}}
\put(134.86,46.29){\circle{1.2}}
\put(134.86,46.29){\circle{1.2}}
\put(138.82,46.29){\circle{1.2}}
\put(138.82,46.29){\circle{1.2}}
\put(97.74,48.57){\circle*{1}}
\put(102.43,48.57){\circle*{1}}
\put(108.54,48.57){\circle*{1}}
\put(113.36,48.57){\circle*{1}}
\put(117.9,48.57){\circle*{1}}
\put(122.07,48.57){\circle*{1}}
\put(126.05,48.57){\circle{1.2}}
\put(126.05,48.57){\circle{1.2}}
\put(129.05,48.57){\circle{1.2}}
\put(129.05,48.57){\circle{1.2}}
\put(132.25,48.57){\circle{1.2}}
\put(132.25,48.57){\circle{1.2}}
\put(135.71,48.57){\circle{1.2}}
\put(135.71,48.57){\circle{1.2}}
\put(139.63,48.57){\circle{1.2}}
\put(139.63,48.57){\circle{1.2}}
\put(96.63,50.86){\circle*{1}}
\put(100.81,50.86){\circle*{1}}
\put(107.16,50.86){\circle*{1}}
\put(111.9,50.86){\circle*{1}}
\put(116.47,50.86){\circle*{1}}
\put(120.66,50.86){\circle*{1}}
\put(124.3,50.86){\circle*{1}}
\put(126.9,50.86){\circle{1.2}}
\put(126.9,50.86){\circle{1.2}}
\put(129.87,50.86){\circle{1.2}}
\put(129.87,50.86){\circle{1.2}}
\put(133.1,50.86){\circle{1.2}}
\put(133.1,50.86){\circle{1.2}}
\put(136.55,50.86){\circle{1.2}}
\put(136.55,50.86){\circle{1.2}}
\put(140.43,50.86){\circle{1.2}}
\put(140.43,50.86){\circle{1.2}}
\put(95.63,53.14){\circle*{1}}
\put(99.13,53.14){\circle*{1}}
\put(105.82,53.14){\circle*{1}}
\put(110.47,53.14){\circle*{1}}
\put(115.07,53.14){\circle*{1}}
\put(119.25,53.14){\circle*{1}}
\put(123.32,53.14){\circle*{1}}
\put(125.37,53.14){\circle*{1}}
\put(127.67,53.14){\circle{1.2}}
\put(127.67,53.14){\circle{1.2}}
\put(130.7,53.14){\circle{1.2}}
\put(130.7,53.14){\circle{1.2}}
\put(133.95,53.14){\circle{1.2}}
\put(133.95,53.14){\circle{1.2}}
\put(137.37,53.14){\circle{1.2}}
\put(137.37,53.14){\circle{1.2}}
\put(141.21,53.14){\circle{1.2}}
\put(141.21,53.14){\circle{1.2}}
\put(94.8,55.43){\circle*{1}}
\put(97.32,55.43){\circle*{1}}
\put(104.53,55.43){\circle*{1}}
\put(109.04,55.43){\circle*{1}}
\put(113.7,55.43){\circle*{1}}
\put(117.87,55.43){\circle*{1}}
\put(121.8,55.43){\circle*{1}}
\put(125.57,55.43){\circle{1.2}}
\put(125.57,55.43){\circle{1.2}}
\put(128.46,55.43){\circle{1.2}}
\put(128.46,55.43){\circle{1.2}}
\put(131.53,55.43){\circle{1.2}}
\put(131.53,55.43){\circle{1.2}}
\put(134.79,55.43){\circle{1.2}}
\put(134.79,55.43){\circle{1.2}}
\put(138.19,55.43){\circle{1.2}}
\put(138.19,55.43){\circle{1.2}}
\put(141.97,55.43){\circle{1.2}}
\put(141.97,55.43){\circle{1.2}}
\put(94.76,57.71){\circle{1.2}}
\put(94.76,57.71){\circle{1.2}}
\put(103.3,57.71){\circle*{1}}
\put(107.62,57.71){\circle*{1}}
\put(112.35,57.71){\circle*{1}}
\put(116.51,57.71){\circle*{1}}
\put(120.48,57.71){\circle*{1}}
\put(123.89,57.71){\circle*{1}}
\put(126.37,57.71){\circle{1.2}}
\put(126.37,57.71){\circle{1.2}}
\put(129.25,57.71){\circle{1.2}}
\put(129.25,57.71){\circle{1.2}}
\put(132.35,57.71){\circle{1.2}}
\put(132.35,57.71){\circle{1.2}}
\put(135.63,57.71){\circle{1.2}}
\put(135.63,57.71){\circle{1.2}}
\put(138.98,57.71){\circle{1.2}}
\put(138.98,57.71){\circle{1.2}}
\put(142.71,57.71){\circle{1.2}}
\put(142.71,57.71){\circle{1.2}}
\end{picture}
\caption{Stacking structure of the zeros of ${}_{eH}H_{n,2,2}(x,y,z)$, $1\le n\le20$, $r=2$, $q=3$: the
real part of each zero is plotted against $n$. Filled dots are real zeros; open circles are
non-real zeros (a complex-conjugate pair gives a single circle).}\label{fig4}
\end{figure}

\noindent\textbf{Stacking structure of zeros.} Figure~\ref{fig4} shows how the zeros of
${}_{eH}H_{n,2,2}(x,y,z)$ develop as the degree runs from $1$ to $20$; for each $n$ we plot the real
parts of the zeros and mark which zeros are real. With $y=-0.1$, $z=0$ the picture is symmetric about $\mathrm{Re}\,x=0$, the zeros spread out
steadily as $n$ grows, and most of them stay real; non-real zeros appear only near the ends of the
range. With $y=z=0.1$ the symmetry is lost: the zeros on the left remain real, while those on the
right form complex-conjugate pairs, which is the beginning of the three branches seen in
Figure~\ref{fig2}.

We stress that everything in this subsection is experimental. Explaining the number of real zeros,
and finding the limiting distribution of the zeros as $n\to\infty$, are questions we leave open.

\section{Concluding remarks}

Integral operators are a standard tool in classical and quantum optics, and integral
representations are often the quickest route to generating relations and summation formulae for
special functions. We end the paper with an integral representation of the 2VTEGHSP, obtained along
the lines of \cite[Section~4]{KYA}.

First, we introduce the 2-index Gould--Hopper--Sheffer polynomials ${}_{\mathcal G}s_n(x,z,w)$,
defined by the generating function
\begin{equation}\label{6.1}
\frac{1}{g(f^{-1}(t))}\exp\big(xf^{-1}(t)+z(f^{-1}(t))^q+w(f^{-1}(t))^r\big)=\sum_{n=0}^{\infty}{}_{\mathcal G}s_n(x,z,w)\frac{t^n}{n!}.
\end{equation}
In view of (\ref{1.6}), and since the operators $z\Dx^{\,q}$ and $w\Dx^{\,r}$ commute, we have the
operational representation
\begin{equation}\label{6.2}
{}_{\mathcal G}s_n(x,z,w)=\exp\big(z\Dx^{\,q}+w\Dx^{\,r}\big)\{s_n(x)\}.
\end{equation}
For $w=0$ they reduce to the GHSP ${}_{H^{(q)}}s_n(x,z)$, and for $z=0$ to the GHSP
${}_{H^{(r)}}s_n(x,w)$.

Next, we recall the integral (valid for $|yT^r|<1$)
\begin{equation}\label{6.3}
\int_0^\infty e^{-u}\exp\big(uyT^r\big)\,du=\frac{1}{1-yT^r},
\end{equation}
which underlies the integral representation (\ref{1.tegh}) of the 2VTEP. Taking $T=f^{-1}(t)$ in
(\ref{6.3}) and using it in the l.h.s.\ of (\ref{2.5}), we have
\begin{equation}\label{6.4}
\int_0^\infty e^{-u}\,\frac{1}{g(f^{-1}(t))}\exp\big(xf^{-1}(t)+z(f^{-1}(t))^q+uy(f^{-1}(t))^r\big)\,du
=\sum_{n=0}^{\infty}\eHs_n(x,y,z)\frac{t^n}{n!}.
\end{equation}
Now, using generating function (\ref{6.1}) (with $w\to uy$) in the l.h.s.\ of (\ref{6.4}), we find
\begin{equation}\label{6.5}
\int_0^\infty e^{-u}\sum_{n=0}^{\infty}{}_{\mathcal G}s_n(x,z,uy)\frac{t^n}{n!}\,du
=\sum_{n=0}^{\infty}\eHs_n(x,y,z)\frac{t^n}{n!}.
\end{equation}
Finally, interchanging the order of summation and integration in (\ref{6.5}) and equating the
coefficients of like powers of $t$ in both sides, we get the following result.

\begin{theorem}\label{T6.1}
The 2VTEGHSP $\eHs_n(x,y,z)$ have the integral representation
\begin{equation}\label{6.6}
\eHs_n(x,y,z)=\int_0^\infty e^{-u}\,{}_{\mathcal G}s_n(x,z,uy)\,du .
\end{equation}
\end{theorem}

\noindent The interchange of summation and integration is justified for polynomials: by (\ref{6.2}),
${}_{\mathcal G}s_n(x,z,uy)$ is a polynomial in $u$ of degree at most $[n/r]$, and
$\int_0^\infty e^{-u}u^k\,du=k!$, so (\ref{6.6}) can also be checked directly against (\ref{2.18}).

We note the following particular cases of (\ref{6.6}).
\begin{enumerate}
\item[(i)] For $z=0$, ${}_{\mathcal G}s_n(x,0,uy)={}_{H^{(r)}}s_n(x,uy)$ and (\ref{6.6}) reduces to the
integral representation
\begin{equation}\label{6.7}
{}_{e^{(r)}}s_n(x,y)=\int_0^\infty e^{-u}\,{}_{H^{(r)}}s_n(x,uy)\,du
\end{equation}
of the 2VTESP in terms of the GHSP, obtained in \cite{KYA}.
\item[(ii)] For $r=q$, the two exponents in (\ref{6.1}) combine, so that
${}_{\mathcal G}s_n(x,z,uy)={}_{H^{(q)}}s_n(x,z+uy)$, and (\ref{6.6}) becomes
\begin{equation}\label{6.8}
\eHs_n(x,y,z)=\int_0^\infty e^{-u}\,{}_{H^{(q)}}s_n(x,z+uy)\,du \qquad (r=q).
\end{equation}
\item[(iii)] For the Hermite member of Example~3.1 with $r=q$, (\ref{6.8}) gives
\begin{equation}\label{6.9}
\eH_{n,m,\nu}(x,y,z)=\int_0^\infty e^{-u}\,{}_{H^{(q)}}H_{n,m,\nu}(x,z+uy)\,du,
\end{equation}
where ${}_{H^{(q)}}H_{n,m,\nu}(x,z)$, with generating function $\exp(\nu xt+z\nu^qt^q-t^m)$, are the
Gould--Hopper--generalized Hermite polynomials. Similarly, for the Laguerre member of Example~3.2,
\begin{equation}\label{6.10}
{}_{eH}L_n^{(\alpha)}(x,y,z)=\int_0^\infty e^{-u}\,{}_{H^{(q)}}L_n^{(\alpha)}(x,z+uy)\,du \qquad (r=q),
\end{equation}
where ${}_{H^{(q)}}L_n^{(\alpha)}(x,z)=\exp(z\Dx^{\,q})\{L_n^{(\alpha)}(x)\}$.
\end{enumerate}
By taking suitable values of the parameters and variables in (\ref{6.6}), we can find integral
representations for all members of the 2VTEGHSP family; and by making use of the special cases
(\ref{2.sp1})--(\ref{2.sp4}), we can obtain integral representations for the corresponding mixed
families.

\medskip
To sum up, we have combined the 2-variable truncated exponential polynomials, the Gould--Hopper
polynomials and the Sheffer sequences into a single family. Working within the monomiality framework
kept the derivations short, and the operational rules of Section~2 proved to be the main tool, since
they carry identities for Sheffer polynomials over to the new family almost mechanically. We used
them for the Hermite, Laguerre, Poisson--Charlier, Bernoulli and Euler members. The applications in
Section~5 were, for us, the most surprising part of the work: the exponential member has a clean
combinatorial meaning, and the zeros of the Hermite and Laguerre members behave in strikingly
different ways.

Several questions remain. One is to find determinantal definitions of the 2VTEGHSP, in the spirit
of \cite{CL} and its later extensions to Sheffer-type families. Another is to study degenerate and
$q$-analogues, together with the corresponding matrix polynomials. The observations of Section~5.2
call for proofs, and the limiting distribution of the zeros as $n\to\infty$ deserves a careful
analysis. Finally, it would be interesting to know whether other members of the family admit
combinatorial interpretations similar to Theorem~\ref{T5.1}.


\end{document}